%% file: Siam-RWC-PSGA.tex
\documentclass[hidelinks,onefignum,onetabnum]{siamart251216}

\input{ex_shared}

\ifpdf
\hypersetup{
  pdftitle={	Relative Weak Convexity and Projected Subgradient Methods: Analysis and Convergence},
  pdfauthor={M. Rahimi and M. Ahookhosh}
}
\fi

\usepackage{enumitem}
\usepackage{amsmath}
\usepackage{amssymb}
\usepackage{xargs}
\usepackage{nicefrac}
\usepackage{subcaption}
\usepackage{booktabs}
\usepackage{bm}
\usepackage{mathrsfs}
\usepackage[normalem]{ulem}
\usepackage{hyperref}

\DeclareMathOperator*\argmin{arg\,min}
\DeclareMathOperator\dist{dist}
\DeclareMathOperator\dom{dom}
\DeclareMathOperator\tr{tr}
\DeclareMathOperator\interior{int}
\DeclareMathOperator\ncone{\mathcal N}
\DeclareMathOperator\proj{proj}
\DeclareMathOperator\D{D_h}
\DeclareMathOperator\rank{rank}
\newcommand\T{\mathcal T}
\newcommand\C{\mathcal C}

\newcommand\I{{\rm I}}
\newcommand\N{\mathbb N}
\newcommand\R{\mathbb R}
\newcommand\B{\mathbb B}
\newcommand\Rinf{\overline\R}
\newcommand\X{\mathcal{X}}
\newcommand\W{\mathcal{W}}
\newcommand\ov{\overline}
\newcommand\wh{\widehat}
\newcommand\wt{\widetilde}
\newcommand{\M}{\mathcal{M}}
\newcommand{\mN}{\mathcal{N}}
\newcommand{\mP}{\mathcal{P}}
\newcommand{\G}{\mathcal{G}}
\newcommand{\mO}{\mathcal{O}}
\newcommand{\mR}{\mathcal{R}}
\newcommand{\mL}{\mathcal{L}}
\newcommand{\J}{\mathcal{J}}
\newcommand{\U}{\mathcal{U}}
\newcommand{\A}{\mathcal{A}}
\newcommand{\msM}{\mathscr{M}}
\newcommand{\msQ}{\mathscr{Q}}
\newcommandx\seq[3][{2=k\in\N_0},{3={}}]{\{#1\}_{#2}^{#3}}
\newcommandx\seqq[3][{2=k\in\N},{3={}}]{\{#1\}_{#2}^{#3}}
\newcommandx\seqj[3][{2=j\in\N_0},{3={}}]{\{#1\}_{#2}^{#3}}
\newcommand\func[3]{#1:#2\rightarrow#3}
\newcommand\innprod[2]{\langle{}#1{},{}#2{}\rangle}
\newcommand\DEF[1]{\emph{#1}}
\newcommandx\set[2][{2={}}]{
		\left\{
			#1
			\ifstrempty{#2}{}{{}\mid{}}%
			#2
		\right\}%
	}

\newlist{enumerateq}{enumerate}{1}
\setlist[enumerateq,1]{%
			label={\rm\textbf{(\alph*)}},
			ref=(\alph*),
			itemsep=3pt,
			 leftmargin=0.7cm
		}

\begin{document}

\maketitle

\begin{abstract}
We introduce a robust deep low-rank optimization model that couples a general class of convex, Lipschitz continuous fidelity losses with a nonsquared inter-layer balancing regularizer. 
First, we prove that its objective is relatively weakly convex with respect to an explicit polynomial kernel for every depth. 
Second, for exactly representable data, we characterize the manifold of global minimizers and establish a sharpness error bound, with and without nonnegativity constraints, when the hidden-layer widths equal the rank; and we show that the width condition cannot be dropped for unequal or overparameterized widths.
Third, for relatively weakly convex problems with sharpness, we identify a tube around the global minimizers that contains no nonoptimal stationary points, and analyze projected subgradient methods within it under a unified class of diminishing step-sizes, obtaining last-iterate rates of the order of the step-size and R-linear convergence for geometric steps. 
Experiments on synthetic data illustrate our theoretical findings, and experiments on CBCL face images corrupted by impulsive noise show competitive recovery performance.
\end{abstract}




\section{Introduction}\label{sec:Introduction}
Low-rank matrix optimization plays a central role in inverse problems, data analysis,
and machine learning \cite{cai2010singular,burer2003nonlinear,li2020nonconvex}.
An alternative to explicit rank constraints is to parameterize a matrix as a product
of low-dimensional factors, as in the Burer--Monteiro approach
\cite{burer2003nonlinear}. Deep matrix factorization extends this idea~to
\begin{center}
    \vspace{1mm}
    $X=W_NW_{N-1}\cdots W_1, \quad
W\in\W:=\prod_{k=1}^N\mathbb{R}^{d_k\times d_{k-1}},$
\vspace{1mm}
\end{center}
with $N\geq 2$, $d_0=n$, $d_N=m$, and $d_k\leq\min\{m,n\}$ $(1\leq k\leq N-1)$. Thus, $\rank(X)\!\leq\! r_{\max}\!:=\!\min_{k}d_k$.
Despite its flexibility in modeling, deep factorization introduces additional symmetries and a
highly nonconvex factor-space geometry
\cite{de2021survey,arora2019implicit,chen2026complete}.

Let $\mathcal{X}\subseteq\mathcal{W}$ be a nonempty, closed, and convex set. We consider\vspace{-2mm}
\begin{equation}\label{eq:lowRankOPTProb}
    \min_{W\in\mathcal{X}}\; f(W):=\ell(W)+R(W),
    \vspace{-2mm}
\end{equation}
where $\ell$ is a data-fidelity term and $R$ is a regularizer.
To accommodate nonsmooth fidelity measures, we call a convex function
$\phi:\mathbb{R}^{m\times n}\to\mathbb{R}_+$ an \emph{$(a,b)$-robust loss}, for
$a,b>0$, if $\phi(0)=0$, $\phi$ is $a$-Lipschitz continuous, and
$\phi(Y)\geq b\|Y\|_F$ for all $Y$ with $\rank(Y)\le 2r_{\max}$. The class contains every matrix norm,
as well as asymmetric losses and other nonsmooth fidelity measures; see
\Cref{tab:robust_losses}. Here, in line with standard usage in the optimization literature
(see, e.g., \cite{li2020nonconvex,charisopoulos2021low}), the term \emph{robust}
refers to the model rather than to a statistical guarantee: the fidelity grows
linearly in the residual (with power one), as the $\ell_1$-loss does, rather than
quadratically, as in least squares. Since a residual of size $t$ contributes
$\mathcal O(t)$ instead of $\mathcal O(t^2)$ to the objective, a few large
residuals, caused, for instance, by outliers or impulsive corruption, cannot
dominate the fit; this is the main motivation for such losses in low-rank
recovery \cite{li2020nonconvex,gillis2018complexity}. The price is the nonsmoothness
of $\phi$ at the origin, which our analysis is designed to handle.

We study the \emph{robust deep low-rank model (RDLM)}, defined by
\cref{eq:lowRankOPTProb} with\vspace{-2mm}
\begin{equation}\label{eq:rdlm}
    \ell(W):=\phi(W_N\cdots W_1-\wt X),\quad
    R(W):=\lambda\textstyle\sum_{k=1}^{N-1}
    \|W_{k+1}^TW_{k+1}-W_kW_k^T\|_F,\vspace{-2mm}
\end{equation}
with $\wt X\!\in\!\R^{m\times n}$ and $\lambda\!>\!0$. The balance penalty
mitigates layerwise scaling ambiguity, while $\phi$ provides the robust fidelity. Both terms in
\cref{eq:rdlm} are generally nonsmooth and nonconvex as functions of the
factors. For sharpness results, we assume
$\rank(\wt X)\!=\!r\!\leq r_{\max}$ and consider either $\mathcal{X}=\mathcal{W}$ or $\mathcal{X}=\mathcal{W}_+$ (nonnegativity constraint).

\begin{table}[H]
\centering
\begin{tabular}{lll}
\hline
\textbf{Loss class} & \textbf{$\phi(Y)$} & \textbf{Conditions} \\ \hline
Matrix norm & $\|Y\|_{\mathrm{mat}}$ & Any matrix norm \\[1mm]
Pinball & $\sum_{i,j}\max\{\sigma Y_{ij},(\sigma-1)Y_{ij}\}$~~ & $0<\sigma<1$ \\[1mm]
Soft nonnegative ~~& $\|Y\|_F+\sigma\sum_{i,j}(-Y_{ij})_+$ & $\sigma>0$ \\[1mm]
Weighted $\ell_1$ & $\sum_{i,j}\omega_{ij}|Y_{ij}|$ & $\omega_{ij}>0$ \\[1mm]
$\ell_1$ measurements & $p^{-1}\|\A(Y)\|_1$ & $\A:\R^{m\times n}\to\R^p$ \\[1mm]
\hline
\end{tabular}
\caption{Examples of $(a,b)$-robust losses: (i) all losses grow linearly in $\|Y\|_F$; (ii) in the measurement loss,
$\A:\R^{m\times n}\to\R^p$ is a linear measurement operator satisfying the rank-$2r_{\max}$ $\ell_1/\ell_2$-restricted isometry property \cite{li2020nonconvex}.}
\label{tab:robust_losses}
\vspace{-6mm}
\end{table}

The closest two-factor precedent is the robust recovery model of
Li et al. \cite{li2020nonconvex}, who establish weak convexity, sharpness,
and linear subgradient convergence for an $\ell_1$ measurement formulation.
For deep factorizations, recent landscape and error-bound analyses focus on
squared Frobenius fidelity with quadratic factor regularization
\cite{chen2026complete,chen2026error}; their gradient error bounds
concern critical sets rather than objective sharpness about global minimizers.
Nonquadratic fidelities, including
$\beta$-divergences, have also been studied in deep nonnegative matrix
factorization \cite{leplat2024deep}, but without the sharpness and
subgradient convergence results sought here. More generally, local
convergence of subgradient methods under sharpness is established for
classically weakly convex objectives \cite{davis2018subgradient}, paraconvex objectives \cite{rahimi2026projected}, and, with
Bregman-type sharpness and Polyak steps, for relatively weakly convex
objectives \cite{stonyakin2023subgradient}. Other approaches to nonsmooth nonconvex optimization
include quasisecant-based methods
\cite{bagirov2013subgradient} and weak-subgradient
methods based on conical supports
\cite{dinc2021weak}.
For weakly convex objectives,
\cite{atenas2023unified} develops a unified
analysis of descent sequences and convergence
rates under subdifferential error bounds,
while \cite{van2024weak} investigates
enlarged approximate subdifferentials
and associated descent schemes.

These theories do not directly resolve RDLM at arbitrary depth.
For $N\geq3$, the negative curvature of the deep fidelity can be unbounded,
so a fixed quadratic perturbation need not make the objective convex.
Relative weak convexity with a nonquadratic Legendre kernel provides the
appropriate global curvature control. Moreover, the balanced minimizers
form a nonisolated set whose geometry depends on the hidden-layer widths;
establishing sharpness requires controlling the residual Jacobian in
directions normal to this set. This geometry, together with local Bregman
bounds, is the basis for a stationarity-free neighborhood and a unified
convergence analysis of normalized projected subgradient methods.

\subsection{\textbf{Contributions}}
Our contributions are fourfold. 
{\it First}, we introduce the RDLM, which couples a general class of $(a,b,r_{\max})$-robust fidelity losses with a nonsquared, hence nonsmooth, inter-layer balancing regularizer. 
{\it Second}, we prove that its objective is relatively weakly convex, for every depth, with respect to an explicit polynomial kernel, and derive norm-domination bounds for the associated Bregman distance. 
{\it Third}, for exactly representable data, we characterize the manifold of balanced global minimizers and establish a sharpness error bound when the hidden-layer widths equal the rank, both for the unconstrained and the nonnegative model, together with a global bound with an explicit constant for two factors; counterexamples show that the bound may fail for unequal or overparameterized hidden-layer widths.
{\it Fourth}, for relatively weakly convex problems with sharpness, we identify a tube around the global minimizers free of nonoptimal stationary points and analyze projected subgradient methods within it under a unified diminishing step-size rule, obtaining last-iterate rates of order $\alpha_k$ without knowledge of $f^*$ and R-linear convergence for geometric steps. Experiments on synthetic data and on corrupted CBCL face images illustrate these results.

\vspace{-2mm}
\subsection{\textbf{Organization}}
\Cref{sec:Preliminaries} reviews the preliminaries.
\Cref{sec:relweakconv} establishes fundamental properties of the RDLM.
\Cref{sec:ps-psga} develops PSGA and analyzes its convergence.
\Cref{sec:numEper} reports numerical results, and
\Cref{sec:discussion} provides conclusion.

\vspace{-2mm}
\section{Preliminaries and notation}\label{sec:Preliminaries}
We denote the standard {\it inner product} and the {\it Euclidean norm} in the $n-$dimensional real {\it Euclidean space}
$\R^n$ by $\langle \cdot,\cdot\rangle$ and 
$\|\cdot\|=\sqrt{\langle \cdot, \cdot\rangle}$, respectively. For a real $m \times n$ matrix $A = [a_{ij}] \in \mathbb{R}^{m\times n}$ the {\it Frobenius norm} is $\Vert A\Vert_F =\sqrt{\sum_{i,j} \vert a_{ij}\vert^2}$ and the entrywise $\ell_1$-norm is $\|A\|_{1,1}=\sum_{i,j} |a_{i,j}|$.
The set of {\it natural numbers} is denoted by $\N$. The notation $x^T$ represents the {\it transpose} of a vector $x\in \mathbb{R}^n$.
The closed ball centered at $0\in\R^n$ with radius $\delta>0$ is expressed as $\B_\delta$.
The {\it interior} of a set $S\subseteq \mathbb{R}^n$ is denoted by 
$\interior S$.
The {\it Euclidean distance} from a point $x\in\R^n$ to a nonempty set $S\subseteq \mathbb{R}^n$ is defined as $\dist(x;S)=\inf_{z\in S} \|z-x\|$. Moreover, the {\it Euclidean projection} of the point $x$ onto $S$ is given by
$\operatorname{proj}_S(x):=\argmin_{z\in S} \|z-x\|$.

For a given function $\func{\varphi}{\R^n}{\Rinf=\R\cup\{+\infty\}}$, the {\it effective domain} of
$\varphi$ is defined as $\dom(\varphi) := \{x \in \R^n : \varphi(x) < +\infty\}$.
The function $\varphi$ is said to be {\it proper} if $\dom(\varphi) \neq \emptyset$.
The {\it indicator} function of a nonempty set $S\subseteq \mathbb{R}^n$, $\func{\delta_S}{\R^n}{\Rinf}$, is defined as $\delta_{S}(x)=0$ if $x\in S$, and $\delta_{S}(x)=+\infty$ otherwise.

In this paper, we consider a class of functions that we subsequently prove to be subdifferentially regular \cite[Definition 2.3.4]{clarke1990optimization}. This property ensures that the standard subdifferentials in variational analysis \cite{rockafellar2011variational,clarke1990optimization,bagirov2014introduction} coincide. Hence, we work throughout with the Fr\'{e}chet subdifferential.
Let $\func{\varphi}{\R^n}{\Rinf}$ be a proper function that is locally Lipschitz at $x\in \dom(\varphi)$. The {\it Fr\'{e}chet subdifferential} of $\varphi$ at $x$, denoted by $\partial \varphi(x)$, is the set of all vectors $\zeta\in \R^n$ satisfying
    $\varphi(y) \ge \varphi(x) + \innprod{\zeta}{y-x} + o(\|y-x\|)$ as $y \to x.$
Given a nonempty set $S\subseteq \dom(\varphi)$, a point $\ov x\in S$ is said to be a {\it stationary} point of the problem $\min_{x\in S} \varphi(x)$ if
$0\in \partial (\varphi+\delta_S)(\ov x)$.


\begin{definition}[{\bf Kernel function}]\label{def:kernel}%
    A proper, lsc, and convex function \(\func{h}{\R^n}{\Rinf}\) is said to be
    a \DEF{kernel function}, if \(\interior\dom(h)\!\neq\emptyset\) and $h\in\C^1(\interior\dom(h))$.
\end{definition}

\begin{definition}[{\bf Bregman distance}]\label{def:Bregman}
Let $\func{h}{\R^n}{\Rinf}$ be a kernel function. The \DEF{Bregman distance} induced by $h$ is the function $\func{\D}{\R^n\times\R^n}{\Rinf_+}$ defined by $\D(x,y):=h(x)-h(y)-\innprod{\nabla h(y)}{x-y}$ for $x\in\dom(h)$ and $y\in\interior\dom(h)$,
and $\D(x,y):=+\infty$ otherwise.
\end{definition}


\vspace{-2mm}
\section{{\bf Robust deep low-rank optimization: Fundamental properties}}\label{sec:relweakconv}
In this section, we establish the relative weak convexity of the RDLM objective and a sharpness error bound for this model. These properties allow us to identify a neighborhood (or tube) around the global minimizer set containing no nonoptimal stationary points and to
analyze the convergence of subgradient methods.

\subsection{Relative weak convexity}
In the following, we establish that the RDLM objective function is relatively weakly convex. To this end, we begin with the definition of relative weak convexity, as an extension of weak convexity, and establish a few essential results before analyzing RDLM.

\begin{definition}[\textbf{Relative weak convexity}]
\label{def:Rweakcon}
Let \(\func{h}{\R^n}{\Rinf}\) be a proper~convex function and $\rho > 0$.
A proper function \(\func{\varphi}{\R^n}{\Rinf}\) is said to be \DEF{$\rho$-weakly convex relative to \(h\) on a nonempty convex set $S \!\subseteq \!\dom(\varphi) \cap \dom(h)$} if \(\varphi+\rho h\) is convex on~$S$.
\end{definition}

Local Lipschitz continuity and subdifferential regularity (see \cite[Definition 2.3.4]{clarke1990optimization}) are fundamental properties in nonsmooth and variational analysis. As in the convex setting, we show that relatively weakly convex functions also possess these properties. Consequently, the Fr\'{e}chet subdifferential is nonempty and coincides with the other standard subdifferentials in variational analysis \cite{rockafellar2011variational,clarke1990optimization,mordukhovich2006variational}.

\begin{theorem}[{\bf Local Lipschitzness and subdifferential regularity}]\label{thm:LocLip-RWC}
    If a proper function \(\func{\varphi}{\R^n}{\Rinf}\) is $\rho$-weakly convex, for some $\rho>0$, relative to a kernel function \(\func{h}{\R^n}{\Rinf}\) on a nonempty convex set $S \subseteq \dom(\varphi) \cap \dom(h)$, then it is locally Lipschitz continuous and subdifferentially regular on $\interior S$.
\end{theorem}
\begin{proof}
    By convexity of $\varphi+\rho h$ and continuous differentiability of $h$, both $\varphi+\rho h$ and $-\rho h$ are locally Lipschitz continuous and subdifferentially regular on $\interior S$; see \cite[Proposition 2.3.6]{clarke1990optimization}. This yields the same properties for their sum $\varphi$ on $\interior S$.
\end{proof}

We next establish the relative weak convexity of a class of composition functions.
We first define relatively smooth mappings (RSM).

\begin{definition}[\textbf{Relatively smooth mapping}]\label{def:RSM}
    Let \(\func{h}{\R^n}{\Rinf}\) be a kernel function, let $S\subseteq \interior\dom(h)$ be a nonempty convex open set, and let $\rho > 0$.
    A mapping $\func{F}{\R^n}{\R^m}$ is said to satisfy \DEF{$\rho$-smoothness  relative to $h$ on $S$} if
    \begin{center}
    \vspace{1mm}
    $\|F(x)-F(y)-J F(y)(x-y)\|\leq \rho \D(x,y), \quad \forall x, y\in S.$
    \vspace{1mm}
    \end{center}
\end{definition}

The following proposition provides a second-order characterization of RSM.

\begin{proposition}[\textbf{Second-order characterization of RSM}]\label{prop:SC-RSM}
    Let the kernel function $\func{h}{\R^n}{\Rinf}$ and the mapping $\func{F}{\R^n}{\R^m}$ be twice continuously differentiable, and let $S\subseteq \interior\dom(h)$ be a nonempty convex open set. If, for some $\rho>0$,
    \begin{center}
        \vspace{1mm}
        $\left\|\nabla^2 F(x)[z, z]\right\| \le \rho\,\nabla^2 h(x)[z,z],\quad \forall x\in S \text{ and}~\forall z\in\R^n,$\\[1mm]
    \end{center}
    then $F$ satisfies $\rho$-smooth relative to $h$ on $S$.
\end{proposition}
\begin{proof}
    For any $x, y \in S$, the exact Taylor remainder formula gives\vspace{-2mm}
    \begin{equation*}
    \begin{split}
        \Big\|F(x) - F(y) &- JF(y)(x-y)\Big\|
        = \left\| \int_0^1 (1-t) \nabla^2 F\big(y+t(x-y)\big)[x-y, x-y]\, dt \right\| \\[-2mm]
        &\le \rho \int_0^1 (1-t)\, \nabla^2 h\big(y+t(x-y)\big)[x-y,x-y]\, dt
        = \rho\, \D(x, y),\\[-2mm]
    \end{split}
    \end{equation*}
    verifying the desired result.
\end{proof}

\Cref{pro:composition-RWC} establishes the relative weak convexity of the composition function $\varphi=\psi\circ F$, where $\psi$ is a convex and Lipschitz function and $F$ is an RMS.

\begin{proposition}[\textbf{Relative weak convexity of composition}]
\label{pro:composition-RWC}
    Let the mapping $\func{F}{\R^n}{\R^m}$ satisfy $\wt \rho$-smoothness, for some $\wt\rho>0$, relative to a kernel function $\func{h}{\R^n}{\Rinf}$ on a nonempty convex and open set $S\subseteq \interior\dom(h)$. Let $\func{\psi}{\R^m}{\Rinf}$ be a convex and Lipschitz continuous function with constant $L_\psi>0$. Then, the composite function $\varphi:=\psi\circ F$ is $\rho$-weakly convex relative to $h$ on $S$ with $\rho=L_\psi \wt\rho$. 
\end{proposition}
\begin{proof}
    Since $\psi$ is convex and $F$ is $\C^1$, the function $\varphi=\psi\circ F$ is locally Lipschitz and subdifferentially regular on $S$ by \cite[Theorem 2.3.10]{clarke1990optimization}. Moreover, $\partial\varphi(x)\!\neq\emptyset$ for all $x\in S$. Fix $x,y\in S$ and $\zeta\in\partial \varphi(x)$. By the chain rule \cite[Theorem 2.3.10]{clarke1990optimization}, there exists $\eta\in\partial \psi(F(x))$ with $\zeta=J F(x)^T\eta$ and $\|\eta\|\le L_\psi$. By the convexity of $\psi$ and $\wt \rho$-smoothness of $F$ relative to $h$,
    \begin{align*}
        \varphi(y)-\varphi(x) -\langle \zeta , y-x\rangle &= \psi(F(y)) -\psi(F(x)) - \langle \eta , JF(x)(y-x)\rangle\\
        &\geq \langle \eta ,F(y)-F(x)- JF(x)(y-x)\rangle\\
        &\geq -\Vert \eta \Vert \,\Vert F(y) - F(x) - JF(x)(y-x)\Vert\geq -L_{\psi}\wt\rho\, \D(y,x).
    \end{align*}
    With $\rho:=L_\psi\wt\rho$, this reads $(\varphi+\rho h)(y)\ge(\varphi+\rho h)(x)+\innprod{\zeta+\rho\nabla h(x)}{y-x}$ for all $y\in S$. Hence, $\varphi+\rho h$ admits at every $x\in S$ an affine minorant on $S$ that is exact at $x$, so it coincides on $S$ with the pointwise supremum of these affine functions and is therefore convex on $S$.
\end{proof}


Let us set $0^0:=1$ and $[k]:=\{1,2,\ldots,k\}$ for any $k\in \N$.
For each $W\in\W$, let\\[1mm]
$\hspace*{3mm}W_{N:1}:=W_N\cdots W_1,\quad
(W_k)_{k=1}^N:=(W_1,\ldots,W_N),\quad
\|W\|_F^2:=\sum_{k=1}^N\|W_k\|_F^2.$\\[1mm]
Let us define the residual space \(\mathcal Y:=\mathbb R^{m\times n}\times\prod_{k=1}^{N-1}\R^{d_k\times d_k}\) and the residual mapping \(\Phi:\W\to\mathcal Y\) by
$\Phi(W):=(\Phi_1(W),\Phi_2(W),\ldots,\Phi_N(W))$ where $\Phi_1(W):=W_{N:1}-\wt X$ and $\Phi_{k+1}(W):=W_{k+1}^{T}W_{k+1}-W_kW_k^{T}$ for $k\in [N-1]$.

\begin{theorem}\label{thm:WCR-LOS}
    The function $\ell(W) = \phi(W_{N:1}- \wt X)$ is $\rho_1$-weakly convex relative to the kernel
    $h_{1}(W) = \|W\|_F^N$
    with $\rho_1 := \tfrac{(N-1)a}{N (N-2)^{\nicefrac{(N-2)}{2}}}$.
\end{theorem}
\begin{proof}
    We first establish that $\Phi_1(W) = W_{N:1} - \wt X$ is a relatively smooth mapping. Let $Z = (Z_k)_{k=1}^N \in \W$. The second directional derivative of $\Phi_1$ at $W$ along $Z$ is given by
    \begin{center}
    \vspace{1mm}
        $\nabla^2 \Phi_1(W)[Z, Z] = 2 \sum_{1 \le j < i \le N}  W_N\ldots W_{i+1} Z_i  W_{i-1}\ldots W_{j+1}  Z_j  W_{j-1}\ldots W_1.$
    \vspace{1mm}
    \end{center}
    Taking the Frobenius norm of both sides and applying the triangle inequality and sub-multiplicativity yields
    \begin{center}
    \vspace{1mm}
        $\|\nabla^2 \Phi_1(W)[Z, Z]\|_F 
        \le \sum_{1 \le j < i \le N} \big(\|Z_i\|_F^2 + \|Z_j\|_F^2\big)\prod_{\substack{k=1\\k\neq i,j}}^{N}\|W_k\|_F.$
    \vspace{1mm}
    \end{center}
    Using the generalized AM-GM inequality, we can bound the product of the remaining $N-2$ weight matrices
    \begin{center}
    \vspace{1mm}
     $\prod_{\substack{k=1\\k\neq i,j}}^{N}\|W_k\|_F \le \left( \tfrac{\sum_{k \neq i,j} \|W_k\|_F^2}{N-2} \right)^{\nicefrac{(N-2)}{2}} \le \tfrac{\|W\|_F^{N-2}}{(N-2)^{\nicefrac{(N-2)}{2}}}.$
    \vspace{1mm}
    \end{center}
    Substituting this back into our bound, we get
    \begin{center}
    \vspace{1mm}
        $\|\nabla^2 \Phi_1(W)[Z, Z]\|_F 
        \le \tfrac{\|W\|_F^{N-2}}{(N-2)^{\nicefrac{(N-2)}{2}}} \sum_{1 \le j < i \le N} \big(\|Z_i\|_F^2 + \|Z_j\|_F^2\big).$
    \vspace{1mm}
    \end{center}
    In the summation over all pairs $1 \le j < i \le N$, each index $k \in [N]$ appears exactly $N-1$ times, i.e.,
    \begin{equation}\label{eq:bound_hessian_phi1}
        \|\nabla^2 \Phi_1(W)[Z, Z]\|_F \le \tfrac{N-1}{(N-2)^{\nicefrac{(N-2)}{2}}} \|W\|_F^{N-2} \|Z\|_F^2.
    \end{equation}
    Using the kernel $h_{1}(W) = \|W\|_F^N$, we have
    \begingroup
    \small
    \begin{align*}
        \innprod{Z}{\nabla^2h_{1}(W)[Z]}_F
        =
        N(N-2) \|W\|_F^{N-4} \innprod{W}{Z}_F^2 + N \|W\|_F^{N-2} \|Z\|^2_F
        \ge N \|W\|_F^{N-2} \|Z\|_F^2.
    \end{align*}
    \endgroup
    Comparing this with \cref{eq:bound_hessian_phi1} shows that
    \begin{center}
    \vspace{1mm}
        $\|\nabla^2 \Phi_1(W)[Z, Z]\|_F \le \widehat{\rho} \innprod{Z}{\nabla^2 h_{1}(W)[Z]},$
    \vspace{1mm}
    \end{center}
    with $\widehat{\rho}:=\tfrac{N-1}{N (N-2)^{\nicefrac{(N-2)}{2}}}$ which ensures that the mapping $\Phi_1$ satisfies $\widehat{\rho}$-smoothness relative to $h_{1}(W) =\|W\|_F^N$ by \Cref{prop:SC-RSM}. Since $\phi$ is convex and $a$-Lipschitz continuous, the function $\ell\!=\!\phi\circ\Phi_1$ is $\rho_{1}$-weakly convex relative to the kernel $h_{1}(W) = \|W\|_F^N$ with $\rho_{1}=a\widehat{\rho}=\frac{(N-1)a}{N (N-2)^{\nicefrac{(N-2)}{2}}}$, due to \Cref{pro:composition-RWC}, completing the proof. 
\end{proof}

\begin{theorem}\label{thm:RWC-Reg}
    The regularizer $R(W)=\lambda \sum_{k=1}^{N-1} \|W_{k+1}^T W_{k+1} - W_k W_k^T\|_F$ is $2\lambda$-weakly convex relative to the kernel $h_2(W) := \|W\|_F^2$.
\end{theorem}

\begin{proof}
    We have $R(W) = \sum_{k=1}^{N-1} \psi(\Phi_{k+1}(W))$ with $\psi(\cdot) = \lambda\|\cdot\|_F$. Let $k \in [N-1]$ and $Z = (Z_j)_{j=1}^N \in \W$. Then, $\nabla^2 \Phi_{k+1}(W)[Z, Z] = 2 Z_{k+1}^T Z_{k+1} - 2 Z_k Z_k^T$, i.e., $\|\nabla^2 \Phi_{k+1}(W)[Z, Z]\|_F \le 2 \|Z_{k+1}\|_F^2 + 2 \|Z_k\|_F^2$. For $\ov{h}_k(W) := \|W_{k+1}\|_F^2+\|W_{k}\|_F^2$, we have $\nabla^2 \ov{h}_k(W)[Z, Z] = 2 \|Z_{k+1}\|_F^2 + 2 \|Z_{k}\|_F^2$, so $\Phi_{k+1}$ is $1$-smooth relative to $\ov h_k$ by \Cref{prop:SC-RSM}. Since $\psi$ is convex and $\lambda$-Lipschitz, \Cref{pro:composition-RWC} shows that $\psi\circ\Phi_{k+1}+\lambda\ov h_k$ is convex for each $k$. Moreover,
    $\sum_{k=1}^{N-1}\ov h_k(W)=\|W_1\|_F^2+2\sum_{k=2}^{N-1}\|W_k\|_F^2+\|W_N\|_F^2$, so that $2h_2-\sum_{k=1}^{N-1}\ov h_k=\|W_1\|_F^2+\|W_N\|_F^2$ is convex. Therefore, 
    \begin{center}
    \vspace{1mm}
    $R+2\lambda h_2=\sum_{k=1}^{N-1}\big(\psi\circ\Phi_{k+1}+\lambda\ov h_k\big)+\lambda\Big(2h_2-\sum_{k=1}^{N-1}\ov h_k\Big),$
    \vspace{1mm}
    \end{center}
    is convex, i.e., $R$ is $2\lambda$-weakly convex relative to $h_2$.
\end{proof}

\begin{theorem}[{\bf Relative weak convexity of RDLM}]\label{thm:RWC-DMF}
    The RDLM objective function $f=\ell+R$ is $2$-weakly convex relative to the kernel $h=\tfrac{\rho_1}{2}h_1+\lambda h_2$, where $\rho_1=\tfrac{(N-1)a}{N(N-2)^{\nicefrac{(N-2)}{2}}}$, $h_1(W)=\|W\|_F^N$, and $h_2(W)=\|W\|_F^2$.
\end{theorem}
\begin{proof}
    The result follows directly from \Cref{thm:WCR-LOS,thm:RWC-Reg}.
\end{proof}

We next introduce the notion of norm-domination, which controls the Bregman distance associated with the kernel function in terms of the underlying norm.

\begin{definition}[{\bf Norm-dominated kernel}]\label{def:norm-dom}
    A kernel \(\func{h}{\R^n}{\Rinf}\) is \DEF{norm-dominated} on a nonempty set $S\subseteq \interior\dom(h)$ by a convex polynomial $\func{P_S}{\R_+}{\R_+}$ with $P_S(0)=P'_S(0)=0$ if 
    \begin{center}
    \vspace{1mm}
    $\D(x,y)\le P_S(\|x-y\|),\quad \forall x\in \dom(h)~\mathrm{and}~\forall y\in S.$
    \vspace{1mm}
    \end{center}
\end{definition}

The above definition is a special case of the notion in \cite{ahookhosh2024high,nesterov2021superfast}, where $P_S$ is a convex function with $P_S(0)=0$.

We first establish that any polynomial norm-domination bound can be simplified into a two-term polynomial consisting solely of the extreme degrees.

\begin{lemma}\label{lem:norm-dominated-general}
    Let $\wt n >\ov n\ge 2$ be integers. Suppose that the kernel function $h: \mathbb{R}^n \to \overline{\mathbb{R}}$ is norm-dominated on a nonempty set $S\subseteq  \interior\dom(h)$ by a convex polynomial function $P_{S}(t) := \sum_{k=\ov n}^{\wt n} c_k t^k$, where $c_k \ge 0$ with $c_{\ov n}, c_{\wt n} > 0$. Then, $h$ is also norm-dominated on $S$ by the two-term convex polynomial function\\[1mm]
        $\hspace*{3.2cm}\ov{P}_{S}(t) := \Big(\sum_{k=\ov n}^{\wt n} c_k \tfrac{\wt n-k}{\wt n-\ov n}\Big) t^{\ov n} + \Big(\sum_{k=\ov n}^{\wt n} c_k \tfrac{k-\ov n}{\wt n-\ov n}\Big) t^{\wt n}.$
\end{lemma}

\begin{proof}
    By the definition of norm-domination, for all $x \in \dom(h)$ and $y \in S$:
    \begin{equation}\label{eq:Dh_poly_bound}
        \textstyle\D(x, y) \le P_{S}(\|x-y\|) = \sum_{k=\ov n}^{\wt n} c_k \|x-y\|^k.
    \end{equation}
    Let us set $\Delta:=x-y$.
    The integer $k \in [\wt n]\setminus[\ov n-1]$ can be expressed as a convex combination $k = \tfrac{\wt n-k}{\wt n-\ov n} \ov n + \tfrac{k-\ov n}{\wt n-\ov n} \wt n$.
    Hence, the convexity of $t \mapsto \|\Delta\|^t$ on $\mathbb{R}_+$ implies that
    $\|\Delta\|^k \le \tfrac{\wt n-k}{\wt n-\ov n} \|\Delta\|^{\ov n} + \tfrac{k-\ov n}{\wt n-\ov n} \|\Delta\|^{\wt n}.$
    Substituting this into \cref{eq:Dh_poly_bound} yields
    \begin{center}
        $\D(x, y) \le \sum_{k=\ov n}^{\wt n} c_k \left( \tfrac{\wt n-k}{\wt n-\ov n} \|\Delta\|^{\ov n} + \tfrac{k-\ov n}{\wt n-\ov n} \|\Delta\|^{\wt n} \right) 
        =\ov{P}_{S}(\|\Delta\|),$
    \end{center}
    ensuring that $h$ is norm-dominated on $S$ by  $\ov{P}_{S}(t)$, giving the result.
\end{proof}

In \Cref{thm:RWC-DMF}, when $N=2$, $h(W)=(\lambda+\tfrac{\rho_1}{2})\|W\|_F^2$, and hence $\D(W, Y) = (\lambda + \tfrac{\rho_1}{2})\|W - Y\|_F^2$, so norm-domination is immediate. For $N \ge 3$, the following theorem establishes that $h$ remains norm-dominated on $S_\delta$ using a convex polynomial with only the extreme degrees $2$ and $N$.

\begin{theorem}[{\bf Norm-dominatedness of $h$}]\label{thm:norm-dom-h}
    Let $N\ge 3$ and $\delta>0$. The kernel function $h$ in \Cref{thm:RWC-DMF} is norm-dominated on $S_\delta:=\{W\in \W : \|W\|_F\le \delta\}$ by a convex polynomial function $\wt P_{S_\delta}(t):=(\lambda+\tfrac{\rho_1}{2}\wt c_1)t^2+\tfrac{\rho_1}{2}\wt c_2t^N$ where
    \begin{center}
    \vspace{1mm}
    $\rho_1= \tfrac{(N-1)a}{N (N-2)^{\nicefrac{(N-2)}{2}}},\quad \wt c_1 := \sum_{k=2}^N \binom{N}{k} \delta^{N-k} \tfrac{N-k}{N-2},\quad \wt c_2 := \sum_{k=2}^N \binom{N}{k} \delta^{N-k} \tfrac{k-2}{N-2}.$
    \vspace{1mm}
    \end{center}
\end{theorem}
\begin{proof}
    By the linearity of the Bregman distance in the kernel, we get
    \begin{equation}\label{eq:Dh_split}
        \D(W, Y) = \tfrac{\rho_1}{2} {\rm D}_{h_1}(W, Y) + \lambda\,{\rm D}_{h_2}(W, Y) \quad W \in \mathcal{W},~ Y \in S_\delta.
    \end{equation}
    Defining $\Delta := W-Y$, the Bregman distance of $h_1$ is expressed as
    \begin{center}
    \vspace{1mm}
        ${\rm D}_{h_1}(W, Y) = \int_0^1 (1-\theta) \innprod{\Delta}{\nabla^2 h_1(Y + \theta\Delta) [\Delta]}_F \, d\theta.$
    \vspace{1mm}
    \end{center}
    The Hessian of $h_1(V) = \|V\|_F^N$ satisfies $\langle Z, \nabla^2 h_1(V) Z \rangle_F \le N(N-1) \|V\|_F^{N-2} \|Z\|_F^2$. Applying the triangle inequality $\|Y + \theta\Delta \|_F \le \|Y\|_F + \theta \|\Delta\|_F$, we obtain
    \begin{align*}
        {\rm D}_{h_1}(W, Y) 
        &\le N(N-1) \|\Delta\|_F^2 \int_0^1 (1-\theta) \left( \|Y\|_F + \theta \|\Delta\|_F \right)^{N-2} d\theta \\
        &= (\|Y\|_F + \|\Delta\|_F)^N - \|Y\|_F^N - N \|Y\|_F^{N-1} \|\Delta\|_F.
    \end{align*}
    Let us consider the function $\varphi(t) := (t + \|\Delta\|_F)^N - t^N - N t^{N-1} \|\Delta\|_F$ for $t \ge 0$. Then,
    \begin{center}
        \vspace{2mm}
        $\varphi'(t) = N \left( (t+\|\Delta\|_F)^{N-1} - t^{N-1} - (N-1)t^{N-2}\|\Delta\|_F \right) = N {\rm D}_{g}(t+\|\Delta\|_F, t)\ge 0,$
        \vspace{2mm}
    \end{center}
    where $g(t) = t^{N-1}$ is convex on $\mathbb{R}_+$ as $N \ge 3$. Thus, $\varphi(t)$ is nondecreasing on $[0, \infty)$. Because $Y \in S_\delta$, we have $\|Y\|_F \le \delta$, yielding
    \begin{center}
        \vspace{1mm}
        ${\rm D}_{h_1}(W, Y) \le \varphi(\delta) = (\delta+\|\Delta\|_F)^N - \delta^N - N \delta^{N-1} \|\Delta\|_F = \sum_{k=2}^N \binom{N}{k} \delta^{N-k} \|\Delta\|_F^k.$
        \vspace{1mm}
    \end{center}
    According to \Cref{lem:norm-dominated-general}, this results in
    \begin{center}
    \vspace{1mm}
     ${\rm D}_{h_1}(W, Y) \le \wt c_1 \|\Delta\|_F^2 + \wt c_2 \|\Delta\|_F^N.$   
    \vspace{1mm}
    \end{center}
    Substituting this and $D_{h_2}(W, Y)=\|\Delta\|_F^2$ into \cref{eq:Dh_split} ensures that $h$ is norm-dominated on $S_\delta$ by the convex polynomial function $\wt P_{S_\delta}$.
\end{proof}

\subsection{Sharpness error bound}
Error bounds play an important role in establishing fast convergence rates for optimization algorithms. In this study, we focus on a specific type of error bound, named the sharpness error bound, which we define next.

\begin{definition}[{\bf Sharpness error bound}]\label{def:sharpbound}
    A proper function $\func{\varphi}{\R^n}{\Rinf}$ is said to admit a \DEF{sharpness error bound (SEB) on a nonempty set $S\subseteq \R^n$}
    if for every $\delta>0$, there exists a constant $\mu>0$ such that
    \begin{center}
    \vspace{1mm}
    $\mu \dist(x; \mathcal{X}^*) \leq \varphi(x) - \varphi^{*}, \quad \forall x \in S\cap \B_\delta,$
    \vspace{1mm}
    \end{center}
    where $\X^*:=\argmin_{x\in S}\varphi(x)$ is nonempty and $\varphi^*:=\inf_{x\in S}\varphi(x)$ is finite. The bound is called \DEF{global} if the inequality holds for all $x\in S$ for some $\mu>0$.
\end{definition}
We consider the RDLM over two feasible sets: the full parameter space
$\X=\W:=\prod_{k=1}^N\mathbb{R}^{d_k\times d_{k-1}}$
and the nonnegative parameter space
$\X=\W_+:=\prod_{k=1}^N\mathbb{R}^{d_k\times d_{k-1}}_+$. We characterize the corresponding sets of global minimizers,
\begin{center}
    \vspace{1mm}
    $\W^*:=\argmin_{W\in\W} f(W)$,\quad and \quad$\W_+^*:=\argmin_{W\in\W_+}f(W),$
    \vspace{1mm}
\end{center}
and establish a sharpness error bound for both unconstrained and nonnegative RDLM. The nonnegative case requires an additional assumption.

We denote the sets of orthogonal and skew-symmetric matrices by
\begin{center}
\vspace{1mm}
    $\mO(d)
:=
\{Q\in\R^{d\times d}:Q^TQ=I_d\},
\quad
{\rm Skew}(d)
:=
\{S\in\R^{d\times d}:S=-S^T\}.$
\vspace{1mm}
\end{center}

The singular value decomposition (SVD) of the observation $\wt X$ with $\operatorname{rank}(\wt X) = r \le r_{max}$ gives
$\wt X = U \Sigma V^T,$
where $U \in \mathbb{R}^{m \times r}$ and $V \in \mathbb{R}^{n \times r}$ have orthogonal columns (i.e., $U^T U = I_r, V^T V = I_r$), and $\Sigma \in \mathbb{R}^{r \times r}$ is the diagonal matrix of strictly positive singular values. To embed these factors into the parameter space $\W$, we introduce a zero-padding projection matrix $Q_{d, r} \in \mathbb{R}^{d \times r}$ as
$Q_{d, r} := \begin{bmatrix} I_r & 0_{r \times (d-r)} \end{bmatrix}^T,$
for any $d \ge r$. Note that $Q_{d, r}^T Q_{d, r} = I_r$. Let us define\vspace{-2.5mm}
\begin{equation}\label{eq:opt-sol}
    \begin{array}{c}
          W_1^* := Q_{d_1, r} \Sigma^{\nicefrac{1}{N}} V^T, \quad W_N^* := U \Sigma^{\nicefrac{1}{N}} Q_{d_{N-1}, r}^T,\\[1mm]
    W_{k+1}^* := Q_{d_{k+1}, r} \Sigma^{\nicefrac{1}{N}} Q_{d_{k}, r}^T, \quad  \forall k\in [N-2].\\[-1mm]
    \end{array}
\end{equation}
It holds that $\rank(W^*_k)=r$ for any $k\in [N]$. Moreover, by this construction, $W^*=(W^*_k)_{k=1}^N$ satisfies the following balanced exact factorization (BEF)\vspace{-2mm}
\begin{equation}\label{eq:BEF}
    W_N^* W_{N-1}^* \cdots W_1^* = \wt X, \quad
    W_{k+1}^{*T} W_{k+1}^* = W_k^* W_k^{*T}, \quad \forall k\in [N-1].\\[-1mm]
\end{equation}
Consequently, $f(W^*)= 0$.
In the unconstrained case, $\X=\W$, since $f(W)\ge 0$ for all $W\in\W$, $W^*\in\X$ is an optimal solution of \cref{eq:lowRankOPTProb} and $f^*=0$. Moreover, using the properties of robust loss $\phi$, $\W^*=\{W\in\W:\Phi(W)=0\}$ is immediate.

Due to the rotational symmetry inherent in deep matrix factorizations, this factorization is not unique. Any sequence of orthogonal transformations between the layers preserves both the end-to-end mapping and the balancing property. Thus, for a given $Z^*=(Z^*_k)_{k=1}^N\in\W^*$ we define the invariant set of optimal parameters as
\begingroup
\small
\begin{center}
\vspace{1.5mm}
$\M(Z^*) := \left\{(Q_k Z_k^*Q_{k-1}^T)_{k=1}^N \in \W : Q_k \in \mO(d_k), \quad \forall k\in[N-1],\,  Q_0=I_n,\, Q_N=I_m\right\}.$
\vspace{1.5mm}
\end{center}
\endgroup
\noindent 
The next three results, which characterize the minimizer manifold (\Cref{pro:gmm}), its tangent spaces (\Cref{prop:RGMM}), and the injectivity of the residual Jacobian on its normal spaces (\Cref{prop:inj-Jac}), are the key technical ingredients of the SEB in \Cref{thm:seb}; to improve readability, their proofs are deferred to \Cref{sec:app}.

\begin{proposition}[\textbf{Geometry of minimizer manifold}]\label{pro:gmm}
    Let $\X=\W$ and $Z^*=(Z^*_k)_{k=1}^N\in \W^*$. Then $\rank(Z^*_k)=r$ for all $k\in [N]$, and
    $\W^*=\M(Z^*)$ 
    is a compact set with $\dim(\W^*) = \nicefrac{1}{2}\sum_{k=1}^{N-1} r(2d_k-r-1)$.
\end{proposition}

For a given $Z^*\in\W^*$, the tangent space of $\W^*$ at $Z^*$, denoted by $\T_{Z^*}\W^*$, is the set of
$Z\in\W$ for which there exist $\varepsilon>0$ and a smooth curve
$\omega:(-\varepsilon,\varepsilon)\to\W^*$ satisfying
$\omega(0)=Z^*$ and
$\omega'(0)=Z.$
Its normal space is the orthogonal complement $\mathcal{N}_{Z^*}\W^*:= \{W\in \W : \innprod{Z}{W}=0,~ \forall Z\in \T_{Z^*}\W^*\}.$


\begin{proposition}[\textbf{Tangent space of $\W^*$}] \label{prop:RGMM}
Let $\X=\W$ and $Z^*\in \W^*$. The tangent space of \(\W^*\) at \(Z^*\) characterizes as
    \begingroup
    \small
    \begin{center}
    \vspace{1mm}
    $\T_{Z^*}\W^* \!=\!
    \left\{ (S_kZ_k^*-Z_k^*S_{k-1})_{k=1}^N\in\!\W \,:\, S_0=0_n, S_N=0_m,  S_k\in{\rm Skew}(d_k),\, k\in [N-1]  \right\}.$
    \vspace{1mm}
    \end{center}
    \endgroup
\end{proposition}

\begin{proposition}[\textbf{Injectivity of Jacobian}]\label{prop:inj-Jac}
Let $d_k=r$ for all $k\in[N-1]$ and $\X=\W$. Let $Z^*\in \W^*$. The Jacobian operator $\J_{Z^*} = \nabla \Phi(Z^*)$ is injective on the normal space $\mN_{Z^*}\mathcal{W}^*.$
\end{proposition}

Next, we establish a global SEB for the RDLM objective function when $N=2$.
Let $\mP_r:=\mO(r)\cap\R_+^{r\times r}$ denote the set of $r\times r$ permutation matrices.

\begin{theorem}[\textbf{Global SEB for $N=2$}]
\label{thm:seb-n2}
Let $N=2$ and $d_1=r=\rank(\wt X)$.
Then, the RDLM objective function $f$ admits a global SEB on $\X=\W$.\\
If, in addition, $\wt X$ admits an SVD, $\wt X=U\Sigma V^T$ with
$U\in\R_+^{m\times r}$ and $V\in\R_+^{n\times r}$,
then $f$ also admits a global SEB on $\X=\W_+$.
\end{theorem}
\begin{proof}
Let $W\in \W$. Set
$H:=\big[W_2^T~~~W_1\big]^T$,
$H^*:=\big[\Sigma^{1/2}U^T ~~~\Sigma^{1/2}V^T\big]^T$.~Then,
\begingroup
\small
\begin{align*}
&\|HH^T-H^*H^{*T}\|_F^2
=\|W_2W_2^T-U\Sigma U^T\|_F^2
+\|W_1^TW_1-V\Sigma V^T\|_F^2
+2\|\Phi_1(W)\|_F^2\\
&\hspace*{5mm}=\|W_2^TW_2\|_F^2+\|W_1W_1^T\|_F^2
+2\|\Sigma\|_F^2
-2\|W_2^TU\Sigma^{1/2}\|_F^2
-2\|W_1V\Sigma^{1/2}\|_F^2
+2\|\Phi_1(W)\|_F^2.
\end{align*}
\endgroup
Moreover,
\begin{center}
\vspace{1mm}
$\|\Phi_1(W)\|_F^2
=\tr(W_2^TW_2W_1W_1^T)
+\|\Sigma\|_F^2
-2\langle W_2^TU\Sigma^{1/2},W_1V\Sigma^{1/2}\rangle_F,$
\vspace{1mm}
\end{center}
\begin{center}
\vspace{1mm}
$\|\Phi_2(W)\|_F^2
=\|W_2^TW_2\|_F^2+\|W_1W_1^T\|_F^2
-2\tr(W_2^TW_2W_1W_1^T).$
\vspace{1mm}
\end{center}
Combining these identities yields
\begin{center}
\vspace{1mm}
$\|HH^T-H^*H^{*T}\|_F^2=4\|\Phi_1(W)\|_F^2
+\|\Phi_2(W)\|_F^2-2\|W_2^TU\Sigma^{1/2}-W_1V\Sigma^{1/2}\|_F^2.$
\vspace{1mm}
\end{center}
Consequently,
\begin{center}
\vspace{1mm}
$\|\Phi_1(W)\|_F^2+\tfrac14\|\Phi_2(W)\|_F^2=\tfrac14\|HH^T-H^*H^{*T}\|_F^2
 +\tfrac12\|W_2^TU\Sigma^{1/2}-W_1V\Sigma^{1/2}\|_F^2,$
\vspace{1mm}
\end{center}
combined with the Procrustes inequality \cite[Lemma 5.4]{tu2016low},
\begin{center}
\vspace{1mm}
$\|HH^T-H^*H^{*T}\|_F
 \ge \sqrt{2(\sqrt2-1)}\,\sigma_r(H^*)
 \dist(H;H^*\mO(r)),$
\vspace{1mm}
\end{center}
and $\sigma_r(H^*)=\sqrt{2\sigma_r(\wt X)}$ coming from $H^{*T}H^*=2\Sigma$, together with
\begin{center}
\vspace{1mm}
$f(W)=\phi(\Phi_1(W))+\lambda\|\Phi_2(W)\|_F\ge\min\{b,2\lambda\}
(\|\Phi_1(W)\|_F^2+\tfrac14\|\Phi_2(W)\|_F^2)^{1/2}$,
\vspace{1mm}
\end{center}
yields $f(W)\ge\mu_0\dist(H;H^*\mO(r))$ where $\mu_0:=\min\{b,2\lambda\}\sqrt{(\sqrt{2}-1)\sigma_r(\wt X)},$
and $\sigma_r(\wt X)>0$ is the smallest nonzero singular value
of $\wt X$. Moreover, by \Cref{pro:gmm},
$\W^*
=\{(Q\Sigma^{1/2}V^T,U\Sigma^{1/2}Q^T):Q\in\mO(r)\}.$ Thus, $\dist(H;H^*\mO(r))=\dist(W;\W^*)$, verifying the result.

Now suppose $W\in \W_+$ and $U,V\ge0$. The orthonormal columns of $U$ and $V$ then have disjoint
supports, so a matrix $H^*P$, $P\in\mO(r)$, is nonnegative
if and only if $P\in \mP_r$. Hence,
$\W^*_+
=\{(Q\Sigma^{1/2}V^T,U\Sigma^{1/2}Q^T):Q\in\mP_r\}.$
Moreover, there exists $c_r>0$ such that
\begin{center}
\vspace{1mm}
$\dist(Q;\mP_r)\le c_r\|[Q]_-\|_F,
 \quad \forall Q\in\mO(r),$
\vspace{1mm}
\end{center}
where $[Q]_-:=\dist(Q;\R^{r\times r}_+)$ stands for the entrywise negative part.
Indeed, if the inequality failed, there would exist
$Q_j\in\mO(r)\setminus\mP_r$ such that
$\tfrac{\|[Q_j]_-\|_F}
{\dist(Q_j;\mP_r)}\to0.$
By compactness, up to a subsequence,
$Q_j\to P\in\mP_r$. Set
$t_j:=\|Q_j-P\|_F$ and
$S_j:=\nicefrac{(P^TQ_j-I_r)}{t_j}$.
Passing to a subsequence, $S_j\to S$
with $\|S\|_F=1$.
Orthogonality yields $S+S^T=0$,
while $\nicefrac{\|[Q_j]_-\|_F}{t_j}\to0$
implies $S_{ik}\ge0$ for all $i\ne k$.
Hence, $S=0$, a contradiction.
Now, choose $Q\in\mO(r)$ with
$\|H-H^*Q\|_F=\dist(W;\W^*)$.
Since $H\ge0$, the disjointness of the column supports ensures
\begin{center}
\vspace{1mm}
$\sqrt{2\sigma_r(\wt X)}\,\|[Q]_-\|_F \le\|[H^*Q]_-\|_F\le\|H-H^*Q\|_F=\dist(W;\W^*),$
\vspace{1mm}
\end{center}
i.e., $\dist(W;\W_+^*)  \le\big(1+c_r\sqrt{\nicefrac{\sigma_1(\wt X)}  {\sigma_r(\wt X)}}\big)\dist(W;\W^*)$.
The assertion follows by setting $\mu_+:=\nicefrac{\mu_0}{
\big(1+c_r\sqrt{\nicefrac{\sigma_1(\wt X)}{\sigma_r(\wt X)}}\big)}$, completing the proof.
\end{proof}

The following theorem establishes an SEB for the unconstrained RDLM when $N\ge 3$ and all hidden-layer dimensions are equal to $r$.

\begin{theorem}[\textbf{SEB for unconstrained RDLM}] \label{thm:seb}
Let $N\ge 3$, $d_k=r$ for all $k\in [N-1]$, and $\X=\W$. Then, the RDLM objective function $f$ admits an SEB~on~$\X$.
\end{theorem}
\begin{proof}
For any point $Z^* \in \W^*$, the restricted Jacobian operator $\J_{Z^*}|_{\mN_{Z^*}\W^*}$ is a linear map acting on a finite-dimensional subspace. Additionally, due to \Cref{prop:inj-Jac}, $\J_{Z^*}$ is injective on this subspace. Thus, its restricted minimum singular value is strictly positive, which implies
\begin{center}
\vspace{1mm}
$\wt{\mu}(Z^*) := \min \left\{ \|\J_{Z^*}[\Delta]\|_F : \Delta \in \mN_{Z^*}\W^*, \, \|\Delta\|_F = 1 \right\} > 0,$
\vspace{1mm}
\end{center}
where the mapping $Z^* \mapsto \widetilde{\mu}(Z^*)$ is  continuous. Since $\W^*$ is compact, by \Cref{pro:gmm}, $\wt{\mu}(\cdot)$ achieves its infimum at some point $Z^*_{\min} \in \W^*$.
Thus,
\begin{equation}\label{eq:uniform_linear_bound}
\|\mathcal{J}_{Z^*}[\Delta]\|_F \ge \widetilde{\mu}(Z^*_{\text{min}}) \|\Delta\|_F, \quad\forall Z^*\in\W^*~\mathrm{and}~\forall \Delta\in\mN_{Z^*}\W^*.
\end{equation}
Furthermore, by the Tubular Neighborhood Theorem, the smoothness and compactness of the submanifold $\W^*$ ensure the existence of an open neighborhood $\W^*\subseteq \U_0 \subset \W$ within which the metric projection operator
\(\proj_{\W^*}(\cdot)\) on $\U_0$
is uniquely defined and continuously differentiable. Let us consider $Z \in \U_0$ and $Z^* := \proj_{\W^*}(Z)$. It follows from the first-order necessary optimality condition that
\begin{equation}\label{eq:displacement_is_normal}
Z - Z^* \in \mN_{Z^*}\W^*, \quad \text{and} \quad \|Z - Z^*\|_F = \dist(Z;\W^*).
\end{equation}
The first-order Fr{\'e}chet Taylor expansion of $\Phi(Z)$ centered at $Z^*$ gives
\begin{center}
\vspace{1mm}
$\Phi(Z) = \Phi(Z^*) + \J_{Z^*}[Z - Z^*] + \mR(Z; Z^*),$
\vspace{1mm}
\end{center}
where $\mR(Z; Z^*)$ represents the error term. It follows from $\Phi(Z^*) = 0$ that
\begin{equation}\label{eq:reverse_triangle_expansion}
\|\Phi(Z)\|_F \ge \|\J_{Z^*}[Z - Z^*]\|_F - \|\mR(Z; Z^*)\|_F.
\end{equation}
Since $Z - Z^*\in\mN_{Z^*}\W^*$, \cref{eq:uniform_linear_bound} yields 
\begin{center}
\vspace{1mm}
$\|\J_{Z^*}[Z - Z^*]\|_F \ge \widetilde{\mu}(Z^*_{\text{min}}) \|Z - Z^*\|_F = \wt{\mu}(Z^*_{\text{min}}) \dist(Z;\W^*).$
\vspace{1mm}
\end{center}
Substituting this into \cref{eq:reverse_triangle_expansion} isolates the metric distance function, i.e.,
\begin{equation}\label{eq:factored_error_bound}
    \|\Phi(Z)\|_F \ge \left( \wt{\mu}(Z^*_{\text{min}}) - \tfrac{\|\mR(Z; Z^*)\|_F}{\dist(Z;\W^*)} \right) \dist(Z;\W^*).
\end{equation}
The remainder ratio satisfies
$\lim_{Z \to Z^*} \tfrac{\|\mR(Z; Z^*)\|_F}{\|Z - Z^*\|_F} = 0,$
and this convergence is uniform over the compact set $\W^*$, by the definition of the Fr\'{e}chet derivative. Thus, there exists $\epsilon > 0$ such that the open tube $\U = \{W \in \U_0 : \dist(W; \W^*) < \epsilon\}$ such that
\begin{center}
\vspace{1mm}
$\tfrac{\|\mR(W; Z^*)\|_F}{\dist(W;\W^*)} \le \tfrac{1}{2}\widetilde{\mu}(Z^*_{\text{min}}) \quad\forall W \in \U.$
\vspace{1mm}
\end{center}
Substituting this into \cref{eq:factored_error_bound} establishes
\begin{equation}\label{eq:final_subregularity}
\tfrac{1}{2}\widetilde{\mu}(Z^*_{\text{min}}) \, \dist(W;\W^*) \le \|\Phi(W)\|_F \quad \forall W \in \mathcal{U}.
\end{equation}
Finally, the structure and scaling properties of the objective yield \vspace{-3mm}
\begin{equation*}
    f(W)\!=\!\phi\big(\Phi_1(W)\big) \!+\! \lambda \sum_{k=2}^{N} \|\Phi_k(W)\|_F\!\ge\! \min\{b, \lambda\} \sum_{k=1}^{N} \|\Phi_k(W)\|_F\!\ge\! \min\{b, \lambda\} \|\Phi(W)\|_F.\\[-2mm]
\end{equation*}
Together with \cref{eq:final_subregularity}, this implies
\begin{center}
\vspace{1mm}
$\mu_{\text{loc}}\dist(W; \W^*) \le  f(W) \quad \forall W \in \U,$
\vspace{1mm}
\end{center}
with $\mu_{\text{loc}}:=\tfrac{1}{2}\min\{b, \lambda\}\wt\mu(W^*_{\text{min}})$, establishing the local sharpness error bound. Now, assume that $\delta>0$ and define the compact set $S_\delta:=\X\cap\B_\delta$. If $S_\delta\subset \U$, the result is verified with $\mu=\mu_{\text{loc}}$. Otherwise, on the nonempty compact shell $S_\delta \setminus \U$, the distance function $\dist(W; \W^*)$ is bounded away from zero, and the continuous objective function $f(W)$ is strictly positive. Thus,
\begin{center}
\vspace{1mm}
$\mu_{\text{shell}} := \inf_{W \in S_\delta \setminus \U} \tfrac{f(W)}{\dist(W; \W^*)} > 0.$
\vspace{1mm}
\end{center}
Choosing $\mu = \min\{\mu_{\text{loc}}, \mu_{\text{shell}}\} > 0$, we obtain
\begin{center}
\vspace{1mm}
$\mu \, \dist(W; \W^*) \le f(W) - f^* \quad \forall W \in S_\delta,$
\vspace{1mm}
\end{center}
confirming the result.
\end{proof}

The following counterexamples show that the SEB may fail when
$r=\min_i d_i$ and the hidden-layer dimensions are unequal, or when
$r<\min_i d_i$ (overparameterization).

\begin{example}[\textbf{Failure of SEB when $\bm {r=\min_i d_i<\max_i d_i}$}]\label{exa:unequal-widths}
Let \(N=3\), \(m=n=2\), \(d_1=1\), \(d_2=2\), \(\lambda>0\), and $\phi(\cdot)=\|\cdot\|_F$. Consider
$\wt X=\begin{bmatrix}1&0\\0&0\end{bmatrix},$
with
$r=\rank(\wt X)=1.$
For \(t\geq0\), define \(W(t)=(W_1(t),W_2(t),W_3(t))\) by
$W_1(t)=\begin{bmatrix}1&0\end{bmatrix},$
$W_2(t)=\begin{bmatrix}1&0\end{bmatrix}^T,$ and
$W_3(t)=\begin{bmatrix}1&0\\0&t\end{bmatrix}$.
Then, \(W_3(t)W_2(t)W_1(t)=\widetilde X\) and
\begin{center}
\vspace{0mm}
$W_2(t)^T W_2(t)-W_1(t)W_1(t)^T=0,\quad
W_3(t)^T W_3(t)-W_2(t)W_2(t)^T
=\begin{bmatrix}0&0\\0&t^2\end{bmatrix}.$
\vspace{0mm}
\end{center}
Thus, \(Z^*:=W(0)\in\W^*\) and \(f(W(t))-f^*=\lambda t^2\). Moreover, the balancing identities together with \(\rank(\wt X)=1\) imply \(\rank(\wh W_3)=1\) for every \(\wh W\in\W^*\). Invoking the Eckart--Young theorem ensures
\begin{center}
\vspace{1mm}
$\|W_3(t)-\wh W_3\|_F
\geq\inf_{\rank(Z)\leq1}\|W_3(t)-Z\|_F
=\sigma_2(W_3(t))=t,
\quad \forall\wh W\in\W^*,$
\vspace{1mm}
\end{center}
and therefore \(\dist(W(t);\W^*)\geq t\). Conversely, \(Z^*\in\W^*\) and \(\|W(t)-Z^*\|_F=t\), i.e., \(\dist(W(t);\W^*)=t\). Consequently,
\begin{center}
\vspace{1mm}
$\tfrac{f(W(t))-f^*}{\dist(W(t);\W^*)}
=\lambda t\longrightarrow0,
\quad\text{as}\quad t\to 0^+.$
\vspace{1mm}
\end{center}
Hence, the SEB may fail even when \(r=\min_{i\in[N-1]}d_i\) if the hidden-layer dimensions are unequal.
\end{example}

\begin{example}[\textbf{Failure of SEB under overparameterization}]\label{ex:equal_overparameterization}
Let $N=3$, $m=n=d_1=d_2=2$, $\lambda>0$, and $\phi(\cdot)=\|\cdot\|_F$. Consider 
$\wt X=\begin{bmatrix}1&0\\0&0\end{bmatrix},$ with $r=\rank(\wt X)=1.$  For $t\in[0,1]$,
define $W(t)=(W_1(t),W_2(t),W_3(t))$ where
$W_k(t)=\begin{bmatrix}1&0\\0&t\end{bmatrix},$ $k=1,2,3$.
Then,
$W_3(t)W_2(t)W_1(t)=\begin{bmatrix}1&0\\0&t^3\end{bmatrix}$,
and $W_{k+1}(t)^TW_{k+1}(t)-W_k(t)W_k(t)^T=0$,
$k=1,2.$
Since $Z^*:=W(0)\in\W^*$ and $f^*=0$, it follows that
$f(W(t))-f^*=t^3$. For any $\wh W\in\W^*$, the product and balance identities imply
$(\wh W_1^T\wh W_1)^3
=\wt X^T\wt X.$
Hence, $\rank(\widehat W_1)=1$, and the balancing identities yield
$\rank(\wh W_k)=1$ for $k=2,3$. Invoking the Eckart--Young theorem, we come to
\begin{center}
\vspace{1mm}
$\|W_k(t)-\wh W_k\|_F
\ge \inf_{\rank(Z)\le1}\|W_k(t)-Z\|_F
=\sigma_2(W_k(t))=t,
\quad k=1,2,3,$
\vspace{1mm}
\end{center}
for every $t\in[0,1]$. Consequently, $\dist(W(t);\W^*)\ge\sqrt3\,t$.
Since $Z^*=W(0)\in\W^*$ and
$\|W(t)-Z^*\|_F=\sqrt3\,t$, we conclude that
$\dist(W(t);\W^*)=\sqrt3\,t.$
Hence,
\begin{center}
\vspace{1mm}
$\tfrac{f(W(t))-f^*}{\dist(W(t);\W^*)}
=\tfrac{t^2}{\sqrt3}\longrightarrow0, \quad\text{as}\quad t\to 0^+.$
\vspace{1mm}
\end{center}
Therefore, the SEB may fail even when all hidden-layer dimensions are equal, if their common width exceeds $\rank(\widetilde X)$.
\end{example}

Next, we establish an SEB for the nonnegative RDLM, $\X=\W_+$, when $N\ge 3$ and all hidden-layer dimensions equal $r$.
For deeper factorizations, we use a nondegeneracy condition on the tangent cone of the nonnegative orthant. Recall that
\begin{center}
\vspace{1mm}
$\T_Z\W_+:=\{W=(W_k)_{k=1}^N\in\W:\,
 (W_k)_{ij}\ge0\ \text{if }(Z_k)_{ij}=0\}.$
\end{center}

\begin{theorem}[\textbf{SEB for nonnegative RDLM}]
\label{thm:seb-nonnegative}
Let $N\ge3$, $d_k=r$ for all $k\in [N-1]$,
and $\X=\W_+$. Suppose that there exists some $Z^*\in\W_+$
satisfying the BEF \cref{eq:BEF}.
Assume further that
\begin{equation}\label{eq:ci-nonnegative}
 \ker\J_Z\cap\T_Z\W_+=\{0\}, \quad
 \forall Z\in\W_+^*.
\end{equation}
Then, $f^*\!\!=\!0$, $\W_+^*\!\!=\!\!\W^*\cap\W_+$, and the RDLM objective function $f$ admits
an~SEB~on~$\X$.
\end{theorem}
\begin{proof}
By \cref{eq:BEF}, $f^*=0$ and
$\W_+^*=\{W\in\W_+:\Phi(W)=0\}=\W^*\cap\W_+$,
which is compact by \Cref{pro:gmm}.
Fix $Z\in\W_+^*$.
By \cref{eq:ci-nonnegative} and the compactness of
$\T_Z\W_+\cap\{W\in \W: \|W\|_F=1\}$, it follows that
\begin{center}
\vspace{1mm}
$\gamma_Z:=\min_{\Delta\in \T_Z\W_+,\,\|\Delta\|_F=1}
 \|\J_Z[\Delta]\|_F>0.$
\vspace{1mm}
\end{center}
For feasible $W$, $W-Z\in \T_Z\W_+$; hence, a Taylor expansion
and $\Phi(Z)=0$ imply, for $W$ sufficiently close to $Z$,
\begin{center}
\vspace{1mm}
 $f(W)\ge\min\{b,\lambda\}\|\Phi(W)\|_F
 \ge\tfrac12\min\{b,\lambda\}\gamma_Z\|W-Z\|_F.$
\vspace{1mm}
\end{center}
This establishes local sharpness at every constrained minimizer.
The compactness of $\W_+^*$ yields a uniform bound near the minimizer
set; continuity and positivity of $f$ on the remaining compact
subset give the claimed error bound.
\end{proof}

\begin{corollary}[\textbf{SEB for nonnegative RDLM under nonnegative SVD}]
\label{cor:seb-nsvd}
Let $N\ge3$, $d_k=r$ for all $k\in [N-1]$,
and $\X=\W_+$. If the compact SVD
$\wt X=U\Sigma V^T$ satisfies $U,V\ge0$, then the RDLM objective function $f$
admits an SEB on $\X$.
\end{corollary}
\begin{proof}
Setting $D=\Sigma^{\nicefrac{1}{N}}$, the point $Z^*=(DV^T,D,\ldots,D,UD)\in\W_+$ satisfies \cref{eq:BEF}. By \Cref{pro:gmm}, every
$Z\in\W^*$ is of the form
\begin{center}
\vspace{1mm}
 $Z_1=Q_1DV^T,\quad
 Z_k=Q_kDQ_{k-1}^T\ (k=2,\ldots,N-1),\quad
 Z_N=UDQ_{N-1}^T,$
\vspace{1mm}
\end{center}
with $Q_k\in\mO(r)$. Since $V\ge0$ has orthonormal columns
with disjoint supports, $Z_1\ge0$ forces $Q_1\ge0$,
hence $Q_1\in\mP_r$. Inductively,
$Z_k\ge0$ implies
$Q_k=Z_kQ_{k-1}D^{-1}\ge0$, i.e., every $Q_k\in\mP_r$.
Thus, all constrained minimizers are permutation-equivalent to $Z^*$.
It remains to verify \cref{eq:ci-nonnegative} at $Z^*$.
By \Cref{prop:RGMM,prop:inj-Jac}, every
$\Delta\in\ker\J_{Z^*}$ satisfies
$\Delta_k=S_kZ_k^*-Z_k^*S_{k-1}$, where
$S_k\in{\rm Skew}(r)$ and $S_0=S_N=0$.
If also $\Delta\in\T_{Z^*}\W_+$, then
$\Delta_1=S_1DV^T$ and the zero entries of $DV^T$
force $(S_1)_{ij}\ge0$ for all $i\ne j$.
By skew-symmetry, $S_1=0$. Since $Z_k^*=D$ for $k=2,\ldots,N-1$, the off-diagonal
zero entries successively force $S_k=0$ for $k=2,\ldots,N-1$.
Hence, $\Delta=0$. Hidden-layer permutations preserve this
property, so \cref{eq:ci-nonnegative} holds at every
$Z\in\W_+^*$. Applying \Cref{thm:seb-nonnegative} completes the proof.
\end{proof}

\section{Stationarity-free tube and algorithm}\label{sec:ps-psga}
Now, let us consider the nonsmooth and nonconvex problem
\begin{equation}\label{problem}
        \min_{x\in \X} f(x),
\end{equation}
under the following standing assumption:

\begin{assumption}[\textbf{Basic assumptions}]\label{ass:basic} For problem \cref{problem}, we assume:
\begin{enumerateq}
\item\label{ass:basic-1} $\func{f}{\R^n}{\Rinf}$ is a proper function that is $\rho$-weakly convex, for some $\rho>0$, relative to a kernel function \(\func{h}{\R^n}{\Rinf}\) on an open convex set $\mathcal O$ with $\X\subseteq\mathcal O\subseteq\interior\dom(h)\cap\interior\dom(f)$;
\item\label{ass:basic-2}  $\X\subseteq \interior\dom(h)\cap\interior\dom(f)$ is a nonempty closed convex set;
\item\label{ass:basic-3} For each $\delta>0$, $h$ is norm-dominated on $S_\delta:=\X\cap\B_\delta$;
\item\label{ass:basic-4} The set of minimizers $\mathcal{X}^*:=\argmin_{x\in \X} f(x)$ is a nonempty compact set, with $f^*>-\infty$ denoting the optimal value;
\item\label{ass:basic-5} The function $f$ admits an SEB on $\X$.
\end{enumerateq}
\end{assumption}

Throughout this section, we assume that
\Cref{ass:basic}
is in effect.
\begin{lemma}[\textbf{Local bounds and constants}]\label{lem:parameters}
    Let $\msM\!:=\!\max\{\|x^*\|:x^*\in\X^*\}$. Let $\vartheta\!>\!\msM$\!. There are constants $L_f,\mu,G_h\!>\!0$ such that the following assertions~hold:
    \begin{enumerateq}
        \item\label{lem:parameters-1} $f$ is $L_f$-Lipschitz continuous on $\X\cap\B_\vartheta$, and $\|\zeta\|\le L_f$ for all $x\in\X\cap\B_\vartheta$ and $\zeta\in\partial f(x)$;
        \item\label{lem:parameters-2} $f(x)-f^* \ge \mu\dist(x;\X^*)$ for all $x\in \X\cap \B_\vartheta$;
        \item\label{lem:parameters-3} It holds that $\tau:=\tfrac{\mu}{L_f}\in (0,1]$;
        \item\label{lem:parameters-4} $f^* \ge f(x) + \innprod{\zeta}{x^*-x} - \rho \D(x^*,x),$ for all $x\in \X$, $x^*\in \X^*$, and $\zeta\in \partial f(x)$;
        \item\label{lem:parameters-5} $\D(x^*,x) \!\le\! G_{h} \dist^2(x;\X^*)$ for all $x\!\in\!\X$ with $\dist(x;\X^*)\!\le\! \tfrac{\mu}{\rho}$
        and~$x^*\in\proj_{\X^*}(x)$.
    \end{enumerateq}
\end{lemma}
\begin{proof}
    \ref{lem:parameters-1} By \cref{thm:LocLip-RWC}, $f$ is locally Lipschitz on the open set $\mathcal O\supseteq\X$. Since $\X\cap\B_\vartheta$ is compact, there exists $\varepsilon>0$ such that the compact set $K:=(\X\cap\B_\vartheta)+\B_\varepsilon$ is contained in $\mathcal O$, and $f$ is Lipschitz continuous on $K$ with some constant $L_f>0$. In particular, $f$ is $L_f$-Lipschitz on $\X\cap\B_\vartheta$, and since every $x\in\X\cap\B_\vartheta$ lies in the interior of $K$, every $\zeta\in\partial f(x)$ satisfies $\|\zeta\|\le L_f$.\\
    \ref{lem:parameters-2} This follows directly from the sharpness assumption and
    \cref{def:sharpbound}.\\
    \ref{lem:parameters-3} Let
    $x\in \X\cap\B_\vartheta$ and
    $x^*\in\proj_{\X^*}(x)$.
    By Assertions \ref{lem:parameters-1} and \ref{lem:parameters-2},
    \begin{center}
    \vspace{1mm}
    $\mu\dist(x;\X^*)
    \leq f(x)-f^*
    \leq L_f\|x-x^*\|
    =L_f\dist(x;\X^*).$
    \vspace{1mm}
    \end{center}
    Consequently,
    $\tau:=\tfrac{\mu}{L_f}\in(0,1].$\\
    \ref{lem:parameters-4} By \Cref{ass:basic}~\ref{ass:basic-1}, there exists $\rho>0$ such that $f+\rho h$ is convex on $\X$. Moreover,
    \cref{thm:LocLip-RWC} ensures that $f$ is subdifferentially regular on $\X$. The desired inequality follows from the subgradient inequality for $f+\rho h$ and the definition of the Bregman distance in \cref{def:Bregman}.\\
    \ref{lem:parameters-5} Using \Cref{ass:basic}~\ref{ass:basic-3} and \Cref{lem:norm-dominated-general}, there exist $\ov c_1, \ov c_2>0$ and $\wt n\ge \ov n\ge 2$ such~that $\D(x^*,x) \le \ov c_1 \|x-x^*\|^{\ov n} + \ov c_2 \|x-x^*\|^{\wt n}$, for all $x\in \X\cap\B_{\delta}$ with $\delta=\msM+\nicefrac{\mu}{\rho}$ and all $x^*\in\proj_{\X^*}(x)$.
    Therefore, the desired bound follows by setting $G_h:=\ov c_1(\tfrac{\mu}{\rho})^{\ov n-2} + \ov c_2 (\tfrac{\mu}{\rho})^{\wt n-2}$.
\end{proof}

Throughout this section, let the parameters $\vartheta, L_f, \mu, \rho, G_h, \tau$ be as in \Cref{lem:parameters}. Moreover, choose $\beta\in (0,1)$ such that $\beta \le\min\{G_h,(\vartheta-\msM)\tfrac{\rho G_h}{\mu}\}$, and define the {\it stationarity-free tube} as
\begin{center}
\vspace{1mm}
$T_\beta :=\Big\{x \in  \X: \dist(x;\X^*) \le \tfrac{\beta\mu}{\rho G_{h}} \Big\}.$
\vspace{1mm}
\end{center}
By construction, $T_\beta\subseteq\X\cap\interior\B_\vartheta$ and $\dist(x;\X^*)\le \nicefrac{\mu}{\rho}$ for all $x\in T_\beta$. As shown below, $T_\beta$ does not contain stationary points of
\cref{problem} outside $\X^*$.

\begin{theorem}[\textbf{Geometry of the relative stationarity-free tube}]
\label{thm:main_relative_tube}
The stationarity-free tube $T_\beta$ satisfies the following properties:
\begin{enumerateq}
    \item\label{thm:main_relative_tube:1} Every $x \in T_\beta \setminus \X^*$ and subgradient $\zeta \in \partial f(x)$ satisfy
        \begin{center}
    \vspace{1mm}
    $\|\zeta\| \ge \dist(0; \partial f(x)) \ge (1 - \beta)\mu > 0$,
    \end{center}
    \begin{center}
    \vspace{1mm}
    $\dist(0; \partial f(x)) \ge \rho G_h \tfrac{1-\beta}{\beta}\dist(x;\X^*).$
    \vspace{1mm}
    \end{center}
    Moreover, $\dist\big(0;\partial (f+\delta_\X)(x)\big)\ge(1-\beta)\mu>0$. In particular, $T_\beta$ contains no stationary point of \cref{problem} outside $\X^*$.
    \item\label{thm:main_relative_tube:2} Let $x \in T_\beta \setminus \X^*$, $x^* \in \proj_{\X^*}(x)$, and $x(t) := x^* + t(x - x^*)$ for $t \in (0, 1]$. Then, for all $\zeta_t \in \partial f(x(t))$,\vspace{-2.5mm}
    \begin{equation}\label{eq:radial_growth_rel}
        \innprod{\zeta_t}{x(t) - x^*} \ge (1 - \beta)\mu \, t \dist(x; \X^*) > 0.\vspace{-2.5mm}
    \end{equation}

    \item\label{thm:main_relative_tube:3} 
    The function $f$ is subdifferentially invex on $T_\beta$ with respect to $\X^*$: for $x\in T_\beta$ and $x^*\in\proj_{\X^*}(x)$, the mapping $\eta \colon \X^*\times T_\beta   \to \R^n$ given by\vspace{-2.5mm}
    \begin{equation}\label{eq:eta_field_rel}
        \eta(x^*, x) :=
        \begin{cases}
            -\,\dfrac{f(x) - f(x^*)}{\min_{\zeta'\in\partial f(x)}\innprod{\zeta'}{x - x^*}}\,(x - x^*), \hspace*{4mm}& \text{if } x \notin \X^*, \\[2mm]
            0, & \text{if } x \in \X^*,
        \end{cases}\vspace{-2.5mm}
    \end{equation}
    satisfies $f(x^*) - f(x) \ge \innprod{\zeta}{\eta(x^*, x)}$ for $\zeta \in \partial f(x)$, and $\|\eta(x^*, x)\| \le \frac{f(x) - f(x^*)}{(1 - \beta)\mu}$.
    \item\label{thm:main_relative_tube:4} Every $x \in T_\beta$, $x^* \in \proj_{\X^*}(x)$, and $\zeta \in \partial f(x)$ satisfy\vspace{-2.5mm}
    \begin{equation}\label{eq:rsi_rel}
        f^* - f(x) \ge \tfrac{1}{1 - \beta} \innprod{\zeta}{x^* - x}.\vspace{-2.5mm}
    \end{equation}
\end{enumerateq}
\end{theorem}
\begin{proof}
Let $x \in  T_\beta \setminus \X^*$, $x^* \in \proj_{\X^*}(x)$, and $\zeta \in \partial f(x)$. By \Cref{lem:parameters}, we~have\vspace{-2.5mm}
\begin{equation}\label{eq:core_inner_prod}
    \innprod{\zeta}{x-x^*} \ge f(x) - f(x^*) - \rho \D(x^*, x)
    \ge \dist(x; \X^*) \big( \mu - \rho G_h \dist(x; \X^*) \big).\vspace{-2.5mm}
\end{equation}
\ref{thm:main_relative_tube:1} Since $x \in  T_\beta$, $\dist(x; \X^*) \le \tfrac{\beta \mu}{\rho G_h}$. Substituting this bound into \cref{eq:core_inner_prod} and applying the Cauchy--Schwarz inequality gives\vspace{-2.5mm}
\begin{equation}\label{eq:key_inner_prod_rel}
    \|\zeta\| \dist(x; \X^*)  \!\ge\!\innprod{\zeta}{x - x^*} \!\ge\! \dist(x; \X^*) \big( \mu - \rho G_h \tfrac{\beta \mu}{\rho G_h} \big) \!=\! (1 - \beta)\mu \dist(x; \X^*).\vspace{-2.5mm}
\end{equation}
Dividing both sides by $\dist(x; \X^*) > 0$ and taking the infimum over $\zeta \in \partial f(x)$ yields the first inequality in \ref{thm:main_relative_tube:1}. The second inequality is derived from the first inequality combined with $\tfrac{\rho G_h}{\beta}\dist(x; \X^*) \le \mu$.

To address stationarity for the constrained problem \cref{problem}, recall that $f$ is locally Lipschitz and subdifferentially regular on the open set $\mathcal O\supseteq\X$ by \cref{thm:LocLip-RWC}, while $\delta_\X$ is convex and hence regular. Therefore, the sum rule \cite[Corollary~3 to Proposition~2.3.3]{clarke1990optimization} gives
$\partial (f+\delta_\X)(x)=\partial f(x)+\ncone_\X(x)$, where $\ncone_\X(x):=\{\nu\in\R^n:\innprod{\nu}{y-x}\le 0,~\forall y\in\X\}$ is the normal cone to $\X$ at x.
Let $\nu\in\ncone_\X(x)$. Since $x^*\in\X^*\subseteq\X$, we have $\innprod{\nu}{x-x^*}\ge 0$, which together with \cref{eq:key_inner_prod_rel} yields
\begin{center}
\vspace{1mm}
$\|\zeta+\nu\|\dist(x;\X^*)\ \ge\ \innprod{\zeta+\nu}{x-x^*}\ \ge\ \innprod{\zeta}{x-x^*}\ \ge\ (1-\beta)\mu\dist(x;\X^*).$
\vspace{1mm}
\end{center}
Dividing by $\dist(x;\X^*)>0$ and taking the infimum over $\zeta\in\partial f(x)$ and $\nu\in\ncone_\X(x)$ gives $\dist\big(0;\partial(f+\delta_\X)(x)\big)\ge(1-\beta)\mu>0$. Hence, $0\notin\partial(f+\delta_\X)(x)$, i.e., no $x\in T_\beta\setminus\X^*$ is a stationary point of \cref{problem}.\\
\ref{thm:main_relative_tube:2} Let $t \in (0, 1]$, $x(t) = x^* + t(x - x^*)$. Observe that
$\|x(t) - x^*\| = t \dist(x; \X^*).$ Furthermore, by the triangle inequality, for any $y^* \in \X^*$,
\begin{center}
\vspace{1mm}
$\|x(t) - y^*\| \ge \|x - y^*\| - \|x - x(t)\| \ge \dist(x;\X^*) - (1-t)\dist(x;\X^*) = t \dist(x;\X^*).$
\vspace{1mm}
\end{center}
Taking the infimum over $y^* \in \X^*$ yields $\dist(x(t);\X^*) \ge t \dist(x;\X^*)$. Consequently,
\begin{center}
\vspace{1mm}
$\dist(x(t);\X^*) = \|x(t) - x^*\| = t \dist(x;\X^*),$
\vspace{1mm}
\end{center}
which confirms $x^* \in \proj_{\X^*}(x(t))$ and $x(t) \in T_\beta \setminus \X^*$.
Then, \cref{eq:core_inner_prod} at $x = x(t)$ yields\vspace{-3mm}
\begin{equation*}
\begin{split}
    \innprod{\zeta_t}{x(t) - x^*} &\ge t \dist(x;\X^*) \big( \mu - \rho G_h t \dist(x;\X^*) \big) \\
    &\ge t \dist(x;\X^*) \big( \mu - \rho G_h t \tfrac{\beta \mu}{\rho G_h} \big) = (1 - \beta t)\mu \, t \dist(x;\X^*),\\[-2.5mm]
\end{split}
\end{equation*}
for all $\zeta_t \in \partial f(x(t))$. Since $t \le 1$, $1 - \beta t \ge 1 - \beta > 0$, establishing \cref{eq:radial_growth_rel}.\\
\ref{thm:main_relative_tube:3} If $x \in \X^*$, then $f(x) = f(x^*)$ and $\eta(x^*,x) = 0$, so the claim holds trivially. Let $x \in T_\beta \setminus \X^*$ and $x^*\in\proj_{\X^*}(x)$. Since $f$ is locally Lipschitz around $x$, the set $\partial f(x)$ is nonempty and compact, and by \cref{eq:key_inner_prod_rel},
\begin{center}
\vspace{1mm}
$m(x):=\min_{\zeta'\in\partial f(x)}\innprod{\zeta'}{x-x^*}\ \ge\ (1-\beta)\mu\dist(x;\X^*)>0.$
\vspace{1mm}
\end{center}
Thus, $\eta(x^*,x)=-\tfrac{f(x)-f(x^*)}{m(x)}(x-x^*)$ is well defined and independent of the choice of subgradient. For every $\zeta\in\partial f(x)$,  $f(x)-f(x^*)\ge 0$ and $\innprod{\zeta}{x-x^*}\ge m(x)$ imply
\begin{center}
\vspace{1mm}
$\innprod{\zeta}{\eta(x^*,x)}=-\tfrac{f(x)-f(x^*)}{m(x)}\innprod{\zeta}{x-x^*}\ \le\ -\big(f(x)-f(x^*)\big)=f(x^*)-f(x).$
\vspace{1mm}
\end{center}
Finally,
\begin{center}
\vspace{1mm}
$\|\eta(x^*, x)\| = \tfrac{f(x) - f(x^*)}{m(x)}\, \dist(x;\X^*) \le \tfrac{f(x) - f(x^*)}{(1 - \beta)\mu \dist(x; \X^*)}\, \dist(x; \X^*) = \tfrac{f(x) - f(x^*)}{(1 - \beta)\mu},$
\vspace{1mm}
\end{center}
justifying the result.\\
\ref{thm:main_relative_tube:4}
In light of \Cref{lem:parameters}~\ref{lem:parameters-5} and \ref{lem:parameters-2} and $\dist(x; \X^*) \le \tfrac{\beta \mu}{\rho G_h}$, it can be deduced
\begin{center}
\vspace{1mm}
$\rho \D(x^*, x) \le \rho G_h \dist^2(x;\X^*) \le \beta \mu \dist(x;\X^*) \le \beta (f(x) - f(x^*)).$
\vspace{1mm}
\end{center}
Together with the relative weak convexity and \Cref{lem:parameters}~\ref{lem:parameters-4}, this implies
\begin{center}
\vspace{1mm}
$\innprod{\zeta}{x^* - x} \le f(x^*) - f(x) +\rho \D(x^*, x) \le (1-\beta) \big(f(x^*) - f(x)\big).$
\vspace{1mm}
\end{center}
Dividing by $1 - \beta > 0$ establishes \cref{eq:rsi_rel}, completing the proof.
\end{proof}

\begin{remark}[\textbf{Algorithmic and geometric implications}]
    \Cref{thm:main_relative_tube} as the following geometric implications on $T_\beta$:
    \begin{enumerateq}
        \item[$\bullet$] \textbf{KL property ($\theta = 0$) and error bound:} Assertion \ref{thm:main_relative_tube:1} establishes that $f$ satisfies the Kurdyka--{\L}ojasiewicz (KL) property (see, e.g., \cite{lojasiewicz1963propriete}) on $T_\beta$ with  exponent $\theta = 0$. Additionally, the second inequality is an error bound. Geometrically, the sharp lower bound on the subgradient norm ensures that $T_\beta$ is entirely devoid of nonoptimal stationary points.
        \item[$\bullet$] \textbf{Star-strict quasiconvexity (Radial monotonicity):} By Assertion \ref{thm:main_relative_tube:2}, $f$ is strictly increasing along the segment from $x^*\in\proj_{\X^*}(x)$ to any $x\in T_\beta\setminus\X^*$. Equivalently, every negative subgradient $-\zeta$ with $\zeta\in\partial f(x)$ makes an acute angle with $x^*-x$.
        \item[$\bullet$] \textbf{Subdifferential invexity:} Assertion \ref{thm:main_relative_tube:3} shows that $f$ is subdifferentially invex on $T_\beta$ with respect to $\X^*$, with a subgradient-independent mapping $\eta$. This is consistent with Assertion \ref{thm:main_relative_tube:1}, that every stationary point in $T_\beta$ is a global minimizer; the bound on $\eta$ shows that $\|\eta(x^*,x)\|\to 0$ as $x\to\X^*$.
    \end{enumerateq}
\end{remark}

The following example illustrates the nonconvex landscape of the RDLM and the existence of a neighborhood of the global minimizers containing no nonoptimal stationary points.

\begin{figure}[htbp]
\vspace{-2mm}
    \centering
    \begin{minipage}[b]{0.50\linewidth}
        \centering
        \includegraphics[
            width=\linewidth,
            height=5.8cm,
            keepaspectratio,
            trim=0.85cm 1.4cm 2.65cm 2.45cm,
            clip
        ]{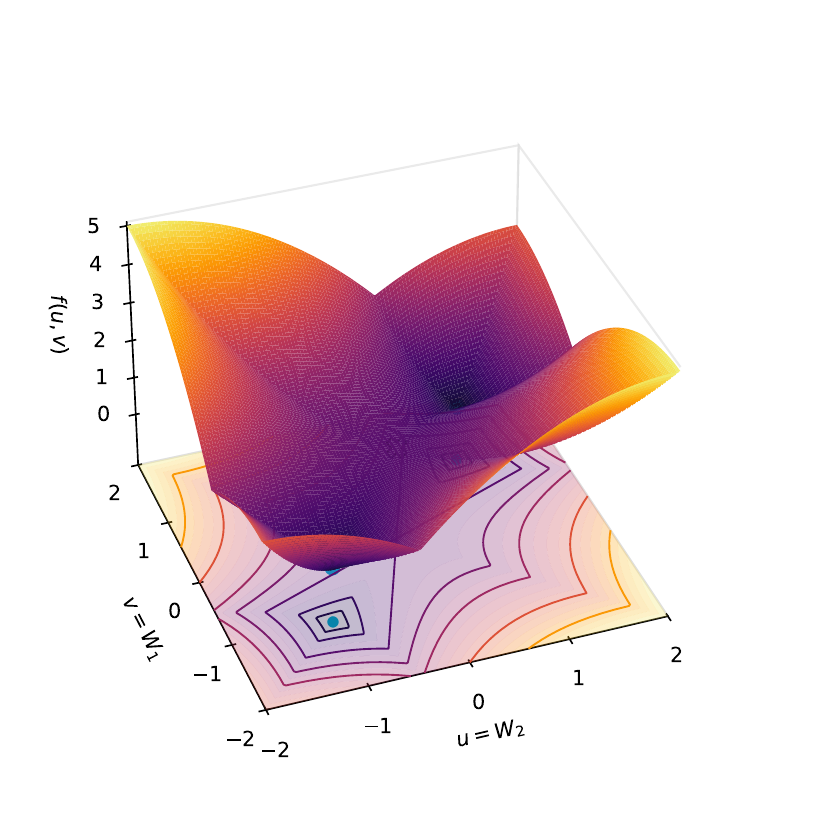}
    \end{minipage}\hfill
    \begin{minipage}[b]{0.48\linewidth}
        \centering
        \includegraphics[
            width=\linewidth,
            height=5.8cm,
            keepaspectratio,
            trim=0.7cm 0.7cm 0.7cm 0.7cm,
            clip
        ]{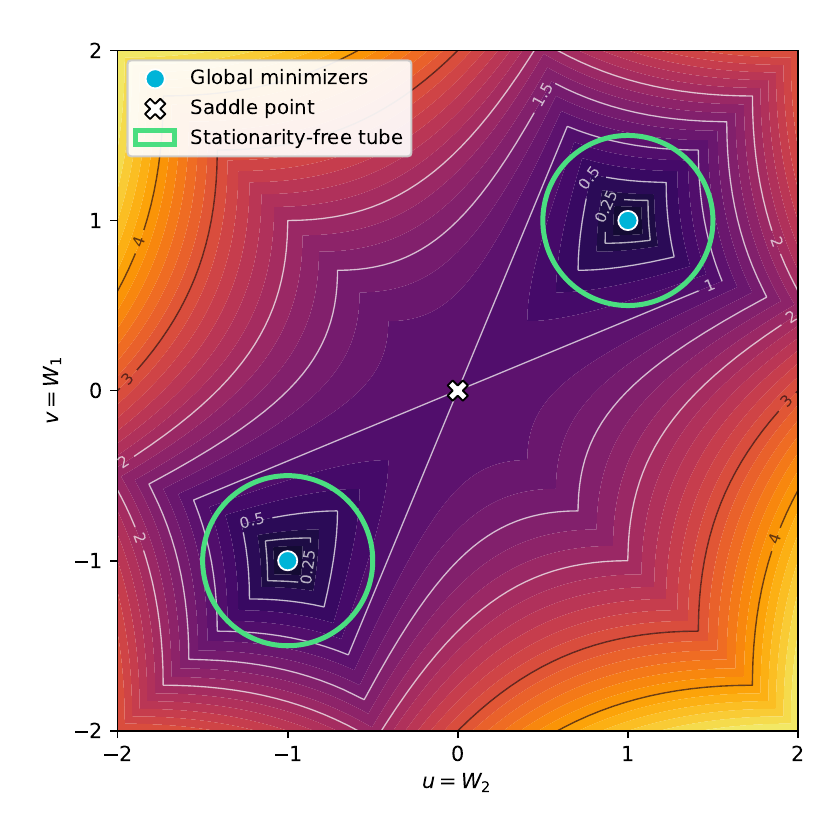}
    \end{minipage}
    \vspace{-2mm}
    \caption{Landscape of the scalar RDLM objective function
    \cref{eq:rdlm-scalar} on $[-2,2]^2$:
    (left) three-dimensional surface;
    (right) contour plot with global minimizers
    at $(1,1)$ and $(-1,-1)$,
    the saddle point at the origin, and
    the stationarity-free tube $T_{0.5}$.}
    \label{fig:rdlm-landscape}
    \vspace{-6mm}
\end{figure}

\begin{example}[\textbf{A two-dimensional RDLM landscape}]
\label{exa:rdlm-landscape}
For $m\!=\!n=d_1=1$, $N\!=\!2$, $\widetilde X=1$, $\phi(t)=|t|$, and
$\lambda=\nicefrac{1}{2}$, the unconstrained RDLM objective function is\vspace{-3mm}
\begin{equation}\label{eq:rdlm-scalar}
    f(u,v)=|uv-1|+\tfrac12|u^2-v^2|,
    \quad \forall(u,v)\in\mathbb R^2.\\[-2.5mm]
\end{equation}
Here $\phi$ is an $(1,1,1)$-robust loss, $f^*=0$,
and $\mathcal W^*=\{(1,1),(-1,-1)\}$.
Although $f$ is nonsmooth and nonconvex, it is
$\rho$-weakly convex relative to the kernel
$h(u,v)=\tfrac12(u^2+v^2)$ with $\rho=\sqrt2$.
Indeed, $f$ is the maximum, over
$s,t\in\{-1,1\}$, of the quadratic functions
$s(uv-1)+\tfrac{t}{2}(u^2-v^2)$, whose Hessian
matrices
$\bigl(\begin{smallmatrix}t&s\\s&-t\end{smallmatrix}\bigr)$
have eigenvalues $\pm\sqrt2$.
To establish sharpness, lett $x=(u,v)$ and $x^*=(1,1)$. Then
\begin{center}
\vspace{1mm}
$2f(x)
\ge\sqrt{(u^2-v^2)^2+4(uv-1)^2}=\|x-x^*\|\,\|x+x^*\|
 \ge\sqrt2\,\dist(x;\mathcal W^*),$
\vspace{1mm}
\end{center}
where the last inequality follows from
$\max\{\|x-x^*\|,\|x+x^*\|\}\ge\sqrt2$.
Thus, $f$ admits a global SEB with constant $\mu=\nicefrac{1}{\sqrt 2}$.
Moreover, $D_h(y,x)=\nicefrac12\|y-x\|^2$,
so $G_h=\nicefrac{1}{2}$. Taking $\vartheta=3$, one may use
$L_f=6$ on $\B_3$, while
$M=\max_{x^*\in\mathcal W^*}\|x^*\|=\sqrt2$.
Consequently, choosing $\beta=0.5$ gives the tube
$T_\beta
=\{x:\dist(x;\mathcal W^*)
\le0.5\},$
which satisfies the conditions of the
stationarity-free tube theorem.
On the other hand, $\nabla f(0,0)=0$, and the
origin is a saddle point: for $|t|<1$,
$f(t,t)=1-t^2$ and $f(t,-t)=1+t^2$.
The left and right panels of
\Cref{fig:rdlm-landscape} display, respectively,
the three-dimensional surface and level curves
of \cref{eq:rdlm-scalar}, with the latter
highlighting the certified stationarity-free tube. Note that $T_\beta$ consists of two disjoint disks; in particular, the stationarity-free tube is in general neither convex nor connected.
\end{example}

\vspace{-3mm}
\begin{remark}[\textbf{Relative versus classical weak convexity}]\label{rem:rwc-vs-wc}
In light of \Cref{thm:UDS}, the iterates of PSGA remain in $T_\beta\subseteq\X\cap\B_\vartheta$, and the subgradient inequality is only invoked at pairs $(x,x^*)$ with $x\in T_\beta$ and $x^*\in\proj_{\X^*}(x)$. Although $T_\beta$ need not be convex or connected (\Cref{exa:rdlm-landscape}), it lies in the convex set $\X\cap\B_\vartheta$, on which relative weak convexity reduces to classical weak convexity. Indeed, for $x,y\in\X\cap\B_R$ and $\zeta\in\partial f(x)$, convexity of $f+\rho h$ gives $f(y)\ge f(x)+\innprod{\zeta}{y-x}-\rho\D(y,x)$, and since $P_{S_R}(0)=P_{S_R}'(0)=0$ in \Cref{ass:basic}~\ref{ass:basic-3}, we have $\D(y,x)\le C_R\|y-x\|^2$ with $C_R:=\max_{t\in(0,2R]}P_{S_R}(t)/t^2$; hence, $f$ is classically $2\rho C_R$-weakly convex on $\X\cap\B_R$. Note, however, that this classical modulus depends on $R$: for the kernel of \Cref{thm:RWC-DMF}, $\nabla^2h(W)\preceq\big(\tfrac{\rho_1}{2}N(N-1)\|W\|_F^{N-2}+2\lambda\big)\I$, so it grows like $R^{N-2}$ for $N\ge3$, and no single weak convexity modulus is valid on $\X$. Hence, the results of \cite{davis2018subgradient}, which assume a global weak convexity modulus, do not apply directly to RDLM; applying them would require a prior localization with a radius-dependent and nonexplicit modulus. In contrast, the relative modulus $\rho=2$ is global and explicit in $(a,\lambda,N)$, and the dependence on the localization radius is isolated in the constant $G_h$ of \Cref{lem:parameters}~\ref{lem:parameters-5}, which \Cref{thm:norm-dom-h} makes explicit. 
Consequently, all constants in \Cref{thm:main_relative_tube,thm:UDS} are explicit except the sharpness modulus $\mu$, which is itself explicit for $N=2$ and $\X=\W$ by \Cref{thm:seb}.
\end{remark}

\subsection{PSGA: Projected SubGradient Algorithm}\label{sec:subGradMethod}
We consider the projected subgradient algorithm (PSGA) for solving \cref{problem}, i.e.,\vspace{-2.5mm}
\begin{equation}\label{eq:udalphak}
    x_{k+1} = \proj_\X\!\left(x_k-\alpha_k\tfrac{\zeta_k}{\|\zeta_k\|}\right),\\[-2mm]
\end{equation}
where $\alpha_k>0$ is a unified diminishing step-size defined next.
\begin{definition}[\textbf{Unified diminishing step-size}]\label{def:udalphak}
    We say the step-sizes $\alpha_k=\alpha(k)$, generated by a continuous function $\alpha:[0,\infty)\to (0,\infty)$, is unified diminishing (UD) step-sizes with scale $c\in (0,1)$ if $\alpha_k\to 0$ and the following properties hold:
    \begin{enumerateq}
        \item The function $t\mapsto\alpha(t)$ is convex, strictly decreasing, and differentiable;
        \item The relative decay rate $t \mapsto \nicefrac{|\alpha'(t)|}{\alpha(t)}$ is a nonincreasing function;
        \item $c \alpha(k) \le \alpha(k+1) \le \alpha(k)$ (or equivalently, $c \alpha_k \le \alpha_{k+1} \le \alpha_k$), for all $k\in\N_0$.
    \end{enumerateq}
\end{definition}


\begin{algorithm}[h]
\caption{PSGA (Projected SubGradient Algorithm).}
\label{alg:PSGA}
\begin{algorithmic}
\STATE{\textbf{Input $~$}$x_0\in T_\beta$ and $\alpha_0>0$;}
    \WHILE{the stopping criterion does not hold}
        \STATE{Choose $\zeta_k\in\partial f(x_k)$;}
        \STATE{\textbf{if} $\zeta_k=0$, \textbf{then} \textbf{return} $x_k$;}
        \STATE{Compute $x_{k+1}$ by \cref{eq:udalphak}, update $\alpha_k$ as in Definition~\ref{def:udalphak}
        and set $k=k+1$;}
    \ENDWHILE
    \STATE{Set $x_{\rm out}=x_k$; return $x_{\rm out}$;}
\end{algorithmic}
\end{algorithm}

As discussed in \Cref{rem:rwc-vs-wc}, the RDLM admits no global weak convexity modulus for $N\ge3$, i.e., the analysis of \cite{davis2018subgradient} does not apply directly. Let us also emphasize that the unified diminishing rule encompasses several standard step-size rules used in nonsmooth optimization, e.g.,
\begin{itemize}[leftmargin=*]
    \item \textbf{Polynomial}: $\alpha_{k} = \frac{\nu}{(k+q)^r}$ with $\nu > 0$, $r > 0$, and $q > 0$; 

    \item \textbf{Logarithmic}: $\alpha_{k} = \frac{\nu}{\ln(k+q)}$ with $\nu > 0$ and $q > 1$; 

    \item \textbf{Logarithmic-linear}: $\alpha_{k} = \frac{\nu}{(k+q)\ln(k+q)}$ with $\nu > 0$, $q >1$; 

    \item \textbf{Exponential}: $\alpha_{k} = \nu e^{-(k+1)^q}$ with $\nu > 0$ and $q \in (0,1]$; 

    \item \textbf{Geometric}: $\alpha_{k} = \nu q^k$ with $\nu > 0$ and $q \in (0,1)$. 
\end{itemize}

Here, we emphasize that existing convergence analysis of PSGA for sharp weakly convex or relatively weakly convex problems treat specific step-size rules, see, e.g., \cite{davis2018subgradient,stonyakin2023subgradient,rahimi2026projected}. In contrast, the main contribution of this subsection is a unified analysis based on UD step sizes, which yields a single last-iterate result. Namely, \Cref{thm:UDS} shows that $\dist(x_k;\X^*)$ and $f(x_k)-f^*$ are of order $\alpha_k$ without requiring knowledge of $f^*$, and \Cref{cor:GeoPSGA} recovers R-linear convergence for geometric step-sizes as a special case.

The following theorem establishes the unified convergence rate for the PSGA under UD step-sizes.

\begin{theorem}[{\bf Convergence rate of UD PSGA}]\label{thm:UDS}
    Set
    $A:= \sqrt{\tfrac{1}{(1-\beta)^2\tau^2}+1}.$
    Let $\alpha_k=\alpha(k)$ be a UD step-size with scale $c\in (0,1)$ such that $\alpha_0\!\le\! \min\big\{1,2(1-\beta)\tau\big\} \tfrac{\beta\mu}{\rho G_h}$ and $\tfrac{|\alpha'(0)|}{c\alpha_0} \le \tfrac{(1-\beta)\tau}{2A}$. If \(\seq{x_k}\) is generated by PSGA with the step-size $\alpha_k$ and an initial point $x_0\in  T_\beta$ satisfying $\dist(x_0; \mathcal{X}^*) \le \nicefrac{A\alpha_0}{c} $, then for all $k \ge 0$:
    \begin{center}
    \vspace{1mm}
    $x_k\in T_{\beta}, \quad \dist(x_{k} ; \mathcal{X}^*) \leq \tfrac{A}{c} \alpha_k,
        \quad\text{and}\quad
        f(x_{k})-f^* \leq \tfrac{A L_f}{c} \alpha_k.$
    \vspace{1mm}
    \end{center}
    Moreover, all cluster points of the sequence $\seq{x_k}$ are global optimal solutions. Additionally, if $\alpha_k$ is summable (i.e., $\sum_{k\in \N_0}\alpha_k<\infty$), then $\seq{x_k}$ converges to a global optimal solution $x^*\in \X^*$ and $\|x_k-x^*\|\le \sum_{i\ge k}\alpha_i$.
\end{theorem}
\begin{proof}
    We first show by induction that $\seq{x_k}\subseteq T_{\beta}$. By assumption, $x_0\in T_\beta$. Suppose that $x_k\in T_\beta$, i.e., $\dist(x_{k};\X^*) \leq \tfrac{\beta\mu}{\rho G_h}$, and consequently $x_k\in \X\cap\B_\vartheta$ and  $\dist(x_k;\X^*)\leq\nicefrac{\mu}{\rho}$.
    If $\zeta_k=0$, then $x_k\in\X^*$ by \Cref{thm:main_relative_tube}~\ref{thm:main_relative_tube:1}, and PSGA terminates. Hence, we may assume that $\zeta_k\neq0$ and $x_k\notin\X^*$. Let $x^*\in\proj_{\X^*}(x_k)$.
    Using the nonexpansiveness of $\operatorname{proj}_{X}$ and applying
    \Cref{thm:main_relative_tube}~\ref{thm:main_relative_tube:2}, we obtain\vspace{-2.5mm}
    \begin{equation*}
    \begin{split}
        \dist^2(x_{k+1};\mathcal{X}^*) &
        \leq \Vert(x_{k}-x^*)-\alpha_{k} \tfrac{\zeta_{k}}{\Vert \zeta_{k} \Vert}\Vert^{2} = \Vert x_{k}-x^* \Vert^{2}+\tfrac{2 \alpha_{k}}{\Vert\zeta_{k}\Vert} \langle\zeta_{k}, x^* - x_{k}\rangle + \alpha_{k}^{2}\\
        &\le \dist^2(x_{k};\mathcal{X}^*) -\tfrac{2(1-\beta)\mu\alpha_{k}}{\Vert\zeta_{k}\Vert} \dist(x_{k};\mathcal{X}^*) + \alpha_k^2.\\[-2.5mm]
    \end{split}
    \end{equation*}
    Using $\|\zeta_k\|\le L_f$ and
    $\tau=\nicefrac{\mu}{L_f}$, we get\vspace{-3mm}
    \begin{equation}\label{eq:lem-Basic02}
        \dist^2(x_{k+1};\mathcal{X}^*) \leq \dist^2(x_{k};\mathcal{X}^*) -2(1-\beta)\tau\alpha_{k}\dist(x_{k};\mathcal{X}^*) + \alpha_k^2.\\[-2mm]
    \end{equation}
    We now distinguish two cases: $(i)$ $\dist(x_{k};\mathcal{X}^*)\ge   \tfrac{\alpha_k}{2(1-\beta)\tau}$; $(ii)$ $\dist(x_{k};\mathcal{X}^*)<   \tfrac{\alpha_k}{2(1-\beta)\tau}$.
    In Case~(i), \cref{eq:lem-Basic02} implies
    $\dist^2(x_{k+1};\mathcal{X}^*) \leq \dist^2(x_{k};\mathcal{X}^*)
    \le \big(\tfrac{\beta\mu}{\rho G_h}\big)^2.$
    Next, we consider Case~(ii).
    Since the function
    $t\mapsto t^2 - 2(1-\beta)\tau\alpha_{k} t   + \alpha_{k}^{2}$ is convex
    on $[0,\tfrac{\alpha_{k}}{2(1-\beta)\tau}]$,
    achieving its maximum at $t=0$ or $t=\tfrac{\alpha_{k}}{2(1-\beta)\tau}$, the inequality \cref{eq:lem-Basic02} yields 
    \begin{center}
    \vspace{1mm}
    $\dist^2(x_{k+1};\mathcal{X}^*) \le \max \left\{ \alpha^{2}_{k},~
        \tfrac{\alpha_{k}^2}{4(1-\beta)^2\tau^2} \right \} \le\alpha_0^2 \max \left\{ 1,~
        \tfrac{1}{4(1-\beta)^2\tau^2} \right\}
        \le \big(\tfrac{\beta\mu}{\rho G_h}\big)^2,$
    \vspace{1mm}
    \end{center}
    where the second inequality follows from the bound on $\alpha_{0}$. This completes the induction. Hence, $\seq{x_{k}}\subseteq  T_\beta$.
    
    Set $\mathscr{A}\!:=\!\nicefrac{A}{c}$. We now proceed by induction to prove $\dist(x_k; \mathcal{X}^*)\!\le\! \mathscr{A} \alpha_k$ for~all $k \ge 0$. 
    For $k=0$, the claim holds by initialization. Assume that for some $k \ge 0$, the inductive hypothesis $\dist(x_k;\mathcal{X}^*) \le\mathscr{A} \alpha_k$ holds. 
    We examine two possible cases for the index $k$: $(i')$ $\dist(x_{k};\mathcal{X}^*) \le \frac{1}{(1-\beta)\tau}\alpha_k$; $(ii')$ $\dist(x_{k};\mathcal{X}^*) > \frac{1}{(1-\beta)\tau}\alpha_k$.\\
    In Case~$(i')$, dropping the negative cross-term in \cref{eq:lem-Basic02} yields
    \begin{center}
    \vspace{1mm}
    $\dist^2(x_{k+1};\mathcal{X}^*) \leq \dist^2(x_{k};\mathcal{X}^*)  + \alpha_k^2 \leq \tfrac{1}{(1-\beta)^2\tau^2}\alpha_k^2 + \alpha_k^2 = \Big(\tfrac{1}{(1-\beta)^2\tau^2} + 1\Big)\alpha_k^2.$
    \vspace{1mm}
    \end{center}
    Applying the lower bound ratio $\alpha_k \le \frac{1}{c}\alpha_{k+1}$, this reduces to
    \begin{center}
    \vspace{1mm}
    $\dist^2(x_{k+1};\mathcal{X}^*) \leq \frac{1}{c^2}\Big(\tfrac{1}{(1-\beta)^2\tau^2} + 1\Big)\alpha_{k+1}^2 = \mathscr{A}^{2} \alpha_{k+1}^2.$
    \vspace{1mm}
    \end{center}
    Alternatively, Case~$(ii')$ implies that \( \alpha_k < (1-\beta)\tau\dist(x_{k};\mathcal{X}^*)\). Substituting this strict inequality into the last term of \cref{eq:lem-Basic02} gives
    \begin{align*}
        \dist^2(x_{k+1};\mathcal{X}^*) &< \dist^2(x_{k};\mathcal{X}^*) -2(1-\beta)\tau\alpha_{k} \dist(x_{k};\mathcal{X}^*) + (1-\beta)\tau\alpha_{k}\dist(x_{k};\mathcal{X}^*)\\
        &= \dist^2(x_{k};\mathcal{X}^*) -(1-\beta)\tau\alpha_{k} \dist(x_{k};\mathcal{X}^*).
    \end{align*}
    Let us define the convex quadratic function $\varphi(t) := t^2 - (1-\beta)\tau\alpha_{k} t$, whose maximum over $[0, \mathscr{A} \alpha_k]$ is attained at $t = \mathscr{A} \alpha_k$. Together with the inductive assumption $\dist(x_{k};\mathcal{X}^*) \le \mathscr{A} \alpha_k$, we obtain\vspace{-3mm}
    \begin{equation}\label{eq:phi-bound}
        \dist^2(x_{k+1};\mathcal{X}^*) 
        \leq \varphi\big(\mathscr{A} \alpha_k\big)
        = \mathscr{A}^{2}\alpha_k^2 - (1-\beta) \tau \mathscr{A} \alpha_k^2 = \mathscr{A}^2 \alpha_k^2 \big( 1 - \tfrac{(1-\beta)\tau}{\mathscr{A}} \big).\\[-2mm]
    \end{equation}
    To complete the inductive step, it suffices to show that
    $1 - \tfrac{(1-\beta)\tau}{\mathscr{A}} \le \frac{\alpha_{k+1}^2}{\alpha_k^2},$
    which substituting this into \cref{eq:phi-bound} gives $\dist^2(x_{k+1};\mathcal{X}^*) \le \mathscr{A}^2 \alpha_{k+1}^2$, completing the induction.
    Since $t\mapsto\alpha(t)$ is a convex, strictly decreasing, and differentiable function, it follows that $\alpha(k) - \alpha(k+1) \le -\alpha'(k) = |\alpha'(k)|$. Hence,
    \begin{center}
    \vspace{1mm}
    $1 - \tfrac{\alpha_{k+1}^2}{\alpha_k^2}\le \tfrac{2(\alpha_k - \alpha_{k+1})}{\alpha_k} \le \tfrac{2|\alpha'(k)|}{\alpha(k)}\le \tfrac{2|\alpha'(0)|}{\alpha(0)} \le \tfrac{(1-\beta)\tau}{\mathscr{A}},$
    \vspace{1mm}
    \end{center}
    where the third inequality uses the nonincreasing property of $t \mapsto \frac{|\alpha'(t)|}{\alpha(t)}$ and the last one is derived from the relative decay hypothesis.
    
    The second inequality, $f(x_k) - f^* \le \mathscr{A} L_f\alpha_k$, is derived from the first inequality $\|x_k-x_k^*\|\le\mathscr{A}\alpha_k$ with $x^*_k\in \proj_{\X^*}(x_k)$ and the $L_f$-Lipschitz continuity of $f$ on $X\cap\B_\vartheta$, due to \Cref{lem:parameters}~\ref{lem:parameters-1}.
 Next, we claim that all cluster points of $\seq{x_k}$ are global optimal solutions. It follows from $\seq{x_k}\subseteq T_{\beta}$ that this sequence is bounded. Let $\seqj{x_{k_j}}$ be a subsequence of $\seq{x_{k}}$ converging to a point $\ov x\in \X$ as $j\to \infty$. From $\dist(x_{k};\X^*)\to 0$, it follows that 
    $\dist(\ov x;\X^*) = \lim_{j\to \infty} \dist(x_{k_j};\X^*) =0,$
    which verifies $\ov x\in \X^*$ due to the closeness of $\X^*$, justifying the claim.

    Finally, assume that $\alpha_k$ is summable, i.e., $\sum_{k\in \N_0}\alpha_k<\infty$. The nonexpansiveness of $\proj_{X}$  yields
    $\sum_{k\in \N_0} \|x_{k+1}-x_k\| \le \sum_{k\in \N_0} \alpha_k < \infty$, so is a Cauchy sequence; hence, it converges, and its limit lies in $\X^*$ by the previous claim. Moreover, we deduce $\|x_k-x^*\| \le \sum_{i\ge k} \|x_{i}-x_{i+1}\| \le \sum_{i\ge k}\alpha_i$, validating the desired bound.
\end{proof}

\begin{corollary}[\textbf{R-linear convergence of geometric PSGA}]\label{cor:GeoPSGA}
Set
$A:=\sqrt{\tfrac{1}{(1-\beta)^2\tau^2}+1}.$
Let $\alpha_k=\nu q^k$, where $\nu>0$ and $q\in(0,1)$ satisfy
$\nu\le \min\{1,2(1-\beta)\tau\}\tfrac{\beta\mu}{\rho G_h}$
and
$\tfrac{|\ln q|}{q}\le\tfrac{(1-\beta)\tau}{2A}.$
Suppose that $\{x_k\}_{k\ge0}$ is generated by PSGA with step-sizes
$\{\alpha_k\}_{k\ge0}$ and an initial point $x_0\in T_\beta$
satisfying $\dist(x_0;\mathcal X^*)\le \nicefrac{A\nu}{q}$.
Then $\{x_k\}_{k\ge0}$ converges R-linearly to a global minimizer
$x^*\in\mathcal X^*$ and, for every $k\ge0$,
\begin{center}
\vspace{1mm}
$\dist(x_k;\mathcal X^*)\le A\nu q^{k-1},
\quad
f(x_k)-f^*\le A\nu L_f q^{k-1},\quad \|x_k-x^*\|\le\tfrac{\nu}{1-q}q^k.$
\vspace{1mm}
\end{center}
\end{corollary}

\vspace{-2mm}
\Cref{thm:UDS} and \Cref{cor:GeoPSGA} are local results: as in \cite{davis2018subgradient,li2020nonconvex}, they require an initial point in the stationarity-free tube $T_\beta$, outside of which nonoptimal stationary points may exist (cf.\ the saddle point in \Cref{exa:rdlm-landscape}). 

\begin{remark}[\textbf{Geometric versus non-geometric UD step-sizes}]\label{rem:UD-gain}
Under correctly specified parameters, the geometric schedule of \Cref{cor:GeoPSGA} yields the fastest rate. However, its admissible ratio $q$ depends on the unknown constants $\tau$ and $\beta$, and geometric steps are summable: the iterates can travel at most $\sum_{k\ge0}\alpha_k=\nicefrac{\nu}{1-q}$, so that, if $q$ is chosen too small, PSGA may stall at a nonoptimal point. 
Nonsummable UD schedules, such as polynomial steps with $\nicefrac12<r\le1$, do not have this limitation. Indeed, if $x_0\in T_\beta$ and $\alpha_0\le\min\{1,2(1-\beta)\tau\}\tfrac{\beta\mu}{\rho G_h}$, the first part of the proof of \Cref{thm:UDS} shows that \cref{eq:lem-Basic02} holds for all $k$; summing it gives $\sum_k\alpha_k\dist(x_k;\X^*)<\infty$, hence $\liminf_k\dist(x_k;\X^*)=0$ since $\sum_k\alpha_k=\infty$, and $\dist^2(x_k;\X^*)\le\dist^2(x_j;\X^*)+\sum_{i\ge j}\alpha_i^2$ for $k>j$ then yields $\dist(x_k;\X^*)\to0$, without the relative-decay and initialization conditions of \Cref{thm:UDS}.
When these conditions do hold, \Cref{thm:UDS} complements this qualitative convergence with the explicit last-iterate rate $\mathcal O(\alpha_k)$. Thus, the UD framework quantifies a trade-off between speed (geometric steps) and robustness to misspecified parameters (nonsummable steps).
\end{remark}

\vspace{-2mm}

\section{{\bf Preliminary numerical experiments}}\label{sec:numEper}
In this section, we evaluate the performance of \Cref{alg:PSGA} under the following step-size strategies: \texttt{Pol}:
$\alpha_k=\tfrac{\nu}{\sqrt{k+q}}$;
\texttt{Log}:
$\alpha_k=\tfrac{\nu}{\ln(k+q)}$;
\texttt{Log-Lin}:
$\alpha_k=\tfrac{\nu}{(k+q)\ln(k+q)}$; and
\texttt{Geo}:
$\alpha_k=\nu q^k$.

All experiments\footnote{\href{https://github.com/Morteza-Rahimi68/Robust-Deep-Low-Rank-Model_Progected-Subgradient-Methods}{https://github.com/Morteza-Rahimi68}} were implemented in Python (version 3.12.4) and were conducted on a Dell laptop running Windows 11 Pro (version 25H2), equipped with a 13th Gen Intel Core i7-1370P processor and 64 GB of RAM.

\subsection{Synthetic data}\label{subsec:synthetic}
To examine the convergence behavior of \Cref{alg:PSGA}
in a nonnegative setting that satisfies the sharpness assumptions,
we consider the RDLM with
$\phi(\cdot)=\|\cdot\|_{1,1}$,
$\mathcal X=\mathcal W_+$, $\lambda=0.5$, and
$(m,n,r,N)=(60,50,5,4)$, where
$d_1=d_2=d_3=r$.
We generate $\wt X=U_r\Sigma_r V_r^T$, where
$\Sigma_r=\diag(5,4,3,2,1)$ and
$U_r\in\R_+^{m\times r}$ and $V_r\in\R_+^{n\times r}$
have orthonormal columns constructed by normalizing
random positive entries on disjoint supports.
The balanced factorization
$W^*=\big(
\Sigma_r^{1/4}V_r^T,\,
\Sigma_r^{1/4},\,
\Sigma_r^{1/4},\,
U_r\Sigma_r^{1/4}
\big)\in \mathcal W_+^*$
satisfies $f(W^*)=f^*=0$.
Here, a nonnegative minimizer is available in closed form; the purpose of this controlled benchmark is to test the local convergence rates predicted by \Cref{thm:UDS} for PSGA with projection onto $\W_+$, where the symmetry group of the minimizer set reduces to permutations.
All four methods start from the same feasible point
$W^0=\proj_{\mathcal W_+}(W^*+E)$, where the entries of $E$ are independently sampled
from $\mathcal N(0,0.1^2)$.
The step-size parameters $(\nu,q)$ are set to
$(0.5,3)$, $(0.099,8)$, and $(18.95,2)$ for \texttt{Pol},
\texttt{Log}, and \texttt{Log-Lin}, respectively.
For \texttt{Geo}, we use $(\nu,q)=(0.4,0.97)$ (\texttt{Geo1}) and
$(\nu,q)=(0.4,0.99)$ (\texttt{Geo2}), selected by tuning over the considered data.

\begin{figure}[H]
    \centering
    \begin{minipage}{0.49\textwidth}
        \centering
        \includegraphics[width=\linewidth]{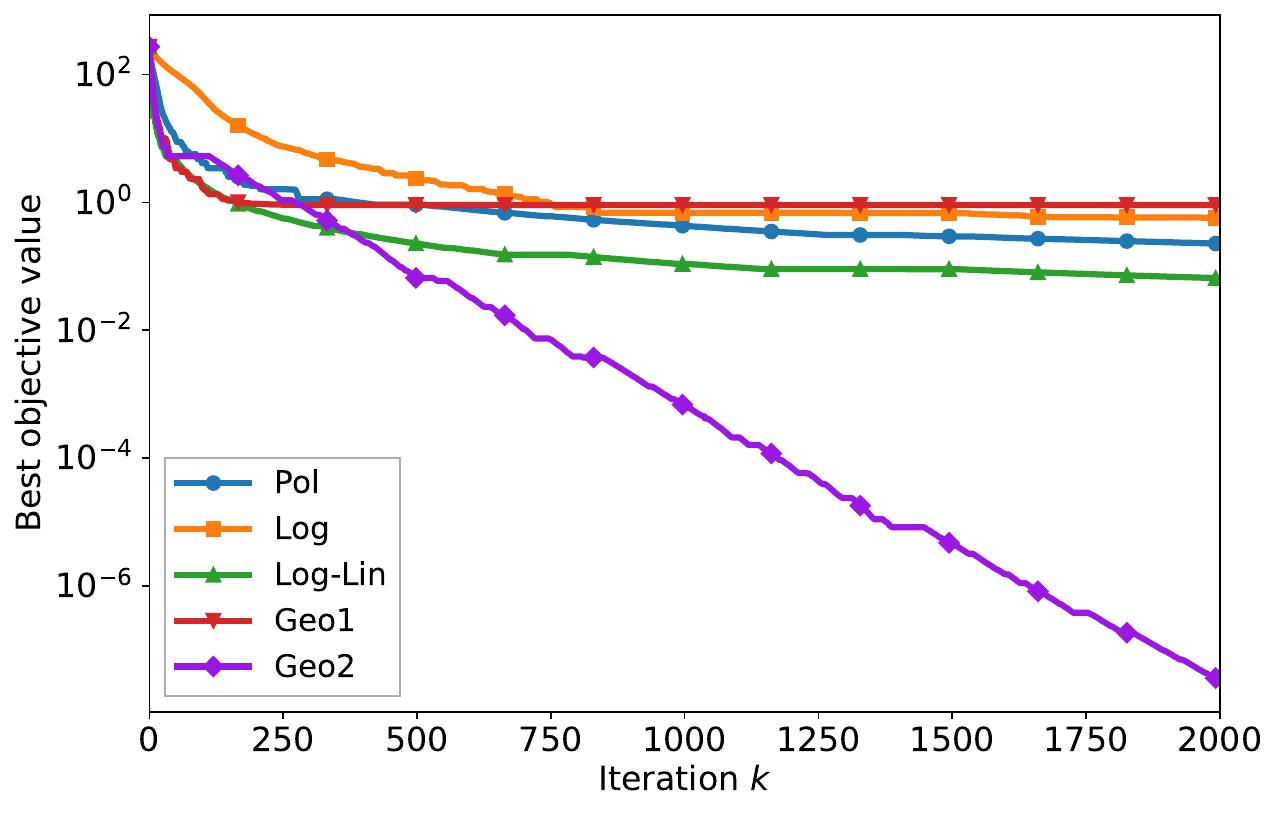}
    \end{minipage}\hfill
    \begin{minipage}{0.49\textwidth}
        \centering
        \includegraphics[width=\linewidth]{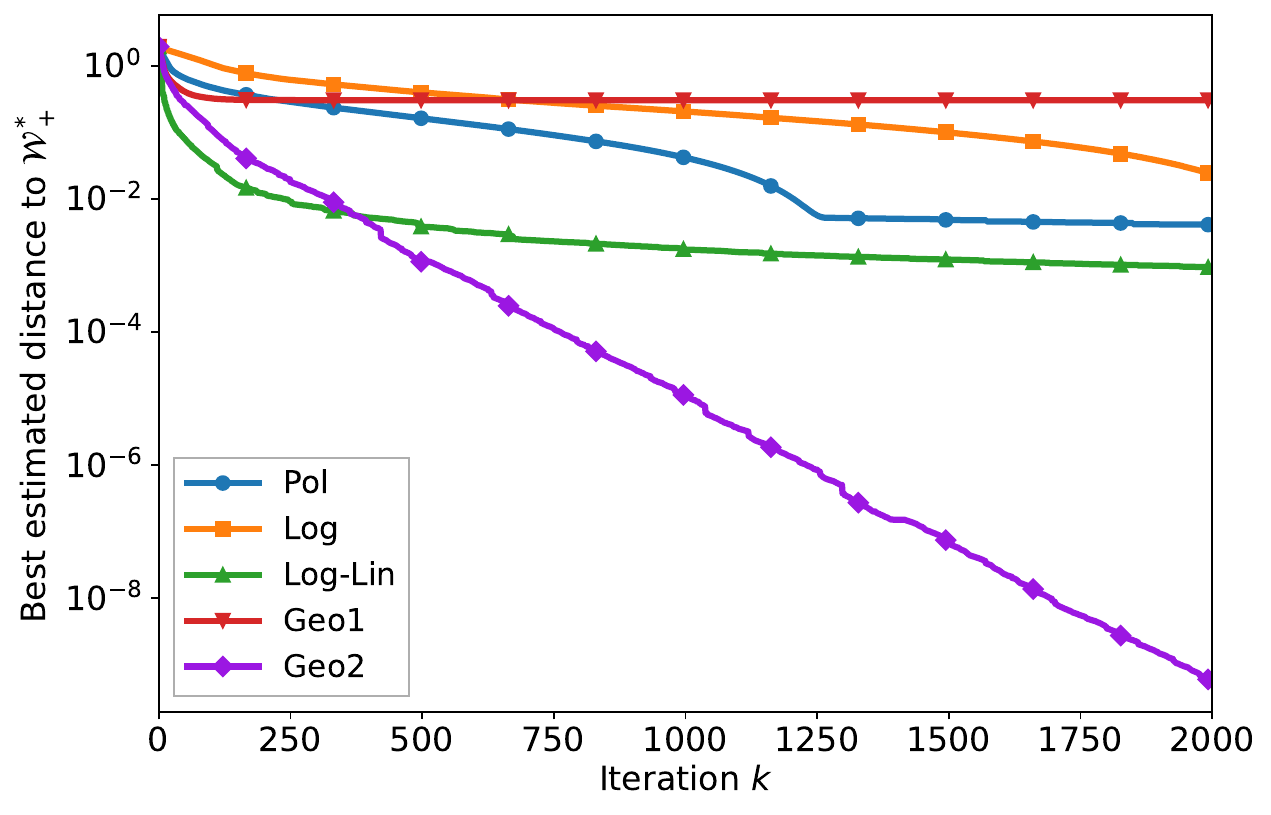}
    \end{minipage}
    \vspace{-3.5mm}
    \caption{Best objective values (left) and best numerically estimated distances to the minimizer set (right) over the first $2{,}000$ PSGA iterations.}
    \label{fig:synthetic_results}
    \vspace{-8mm}
\end{figure}

For each method, \Cref{fig:synthetic_results} displays, over the first $2{,}000$ iterations, the best objective values and the best estimated distances from $W^k$ to $\W^*_+$. Here, this estimated distance is computed by numerically aligning $W^k$ with the orthogonal-group orbit of $W^*_+$ using alternating orthogonal Procrustes steps; it is an estimate rather than a certified exact distance. The \texttt{Geo2} strategy exhibits an approximately straight decay on the semilogarithmic plots and attains substantially smaller objective values and estimated distances. The remaining strategies decrease more gradually, with \texttt{Log-Lin} outperforming \texttt{Log} and \texttt{Pol}; respectively, achieving the best objective value less than $0.00005$, $0.431$, and $0.024$ in $2\times 10^6$ iterations. Notably, \texttt{Geo2} far outperforms \texttt{Geo1}, which illustrates the sensitivity of the geometric strategy to the parameter $q$, as discussed in \Cref{rem:UD-gain}.

\vspace{-3mm}

\subsection{CBCL face dataset}\label{subsec:CBCL}
The Face Database of the Center for Biological and Computational Learning (CBCL) at MIT contains 2,429 training face images, each of size $19\times19$ pixels, and has served as a benchmark for matrix-factorization methods \cite{lee1999learning} to investigate deep factorizations and hierarchical facial features \cite{de2021survey,leplat2024deep}. We investigate the recovery of images corrupted by sparse impulsive perturbations.

We selected 500 training faces using random seed 42, vectorized them as columns of $X_{\mathrm{clean}}\in[0,1]^{361\times500}$, and independently replaced each pixel, with probability $0.1$, by either zero or one. The resulting observation matrix $\wt X\in[0,1]^{361\times500}$ is used for optimization, while $X_{\mathrm{clean}}$ is used only to assess the quality of reconstruction. We consider the unconstrained three-factor RDLM in which $\phi(\cdot)=\|\cdot\|_{1,1}$ and $\mathcal X=\mathcal W$ with $W_1\in\mathbb R^{50\times500}$, $W_2\in\mathbb R^{50\times50}$, and $W_3\in\mathbb R^{361\times50}$.
Thus, the depth and rank are $N=3$ and $r=50$, respectively. Based on preliminary parameter tuning, we use the step-size coefficients $(\nu,q)=(3,2)$, $(1.25,2)$, $(30,2)$, and $(0.75,0.999)$ for \texttt{Pol}, \texttt{Log}, \texttt{Log-Lin}, and \texttt{Geo}, respectively.

Two initialization strategies are examined. For the \emph{balanced SVD initialization}, we write the rank-$r$ truncated SVD of $\wt X$ as $U_r\Sigma_rV_r^T$ and set $D=\Sigma_r^{1/3}$, $W_1^0=DV_r^T$, $W_2^0=D$, and $W_3^0=U_rD$. Hence, $W_3^0W_2^0W_1^0=U_r\Sigma_rV_r^T$ and the initial Gram-balancing penalty vanishes. For \emph{random initialization}, we perturb these factors with Gaussian matrices and rescale the perturbation to satisfy
$\frac{\|W^0-W^{\mathrm{SVD}}\|_F}{\|W^{\mathrm{SVD}}\|_F}=0.5,$
(perturbation seed is 123). Thus, the random factors are at a prescribed distance from the SVD factors, not from an unknown optimal solution.

For comparison, we employ an independently implemented Python version of the cyclic component-wise coordinate-descent (\texttt{CD}) scheme for entrywise $\ell_1$ low-rank approximation  \cite{gillis2018complexity}; the coordinate subproblems are solved by weighted medians. \texttt{CD} minimizes $\|\wt X-UV\|_{1,1}$ over $U\in\mathbb R^{361\times50}$ and $V\in\mathbb R^{50\times500}$. Its initial factors are chosen so that $UV=W_3^0W_2^0W_1^0$ in both initialization settings. 

\begin{figure}[htbp!]
\centering
\begin{subfigure}[t]{0.49\textwidth} \centering\includegraphics[width=\linewidth]{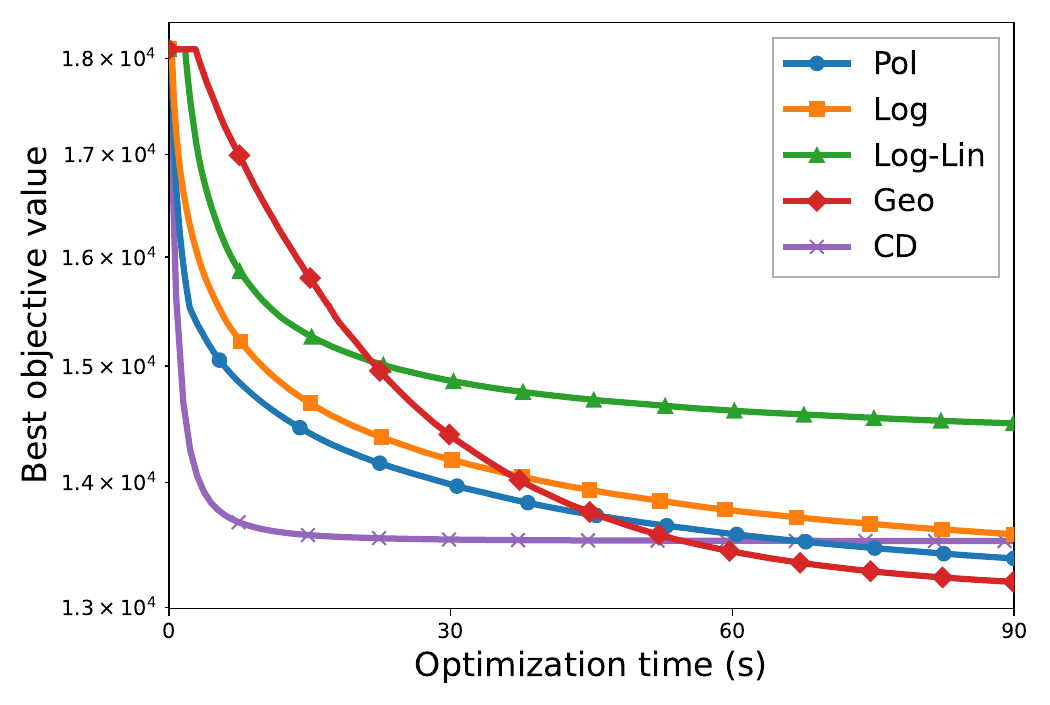}
\end{subfigure}\hfill
\begin{subfigure}[t]{0.49\textwidth}
 \centering\includegraphics[width=\linewidth]{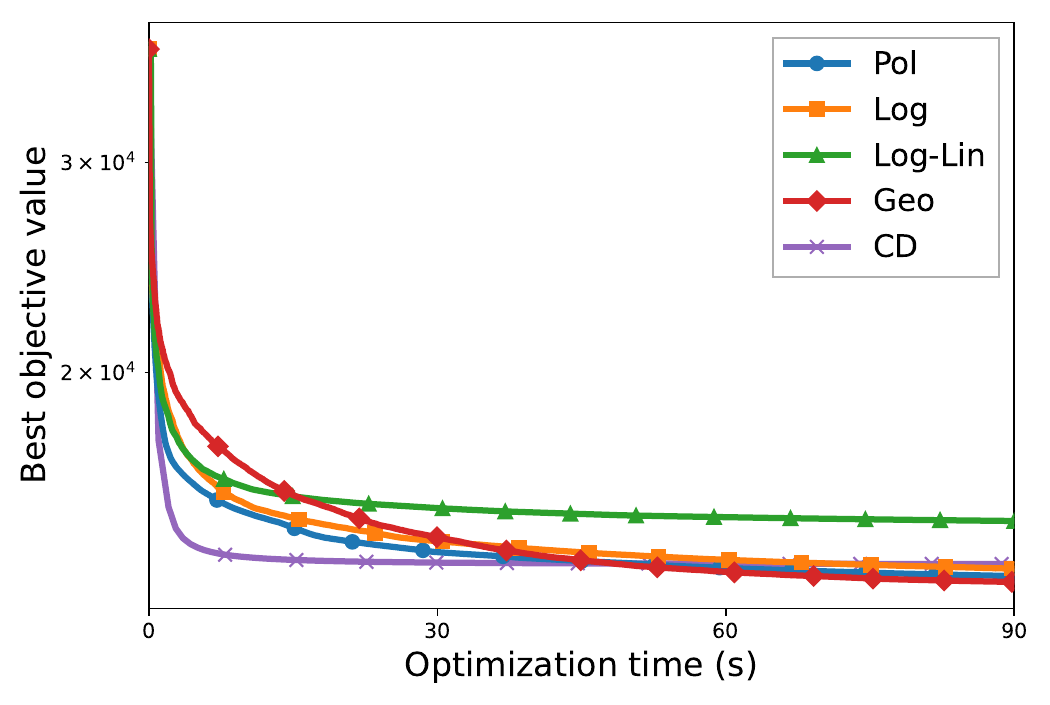}
\end{subfigure}
\vspace{-4mm}
\caption{Best objective values versus optimization time; left: SVD initialization, right: random initialization.}\label{fig:CBCL-convergence}
\vspace{-7mm}
\end{figure}

All PSGA variants and CD are run for $90$ seconds. \Cref{fig:CBCL-convergence} reports the best objective value
as a function
of the optimization time.


\begin{table}[t]
\centering
\setlength{\tabcolsep}{4pt}   
\begin{tabular}{lcccccc}
\toprule
 & \multicolumn{3}{c}{SVD initialization} & \multicolumn{3}{c}{Random initialization} \\
\cmidrule(lr){2-4}\cmidrule(lr){5-7}
Method & 30s & 60s & 90s & 30s & 60s & 90s \\
\midrule
\texttt{Pol}     & 0.059618  & 0.054709 & 0.052292 & 0.058793 & 0.054764 & 0.052717 \\
\texttt{Log}     & 0.059667 & 0.053606 & 0.051039 & 0.059828 & 0.054466  & 0.051903 \\
\texttt{Log-Lin} & 0.064510 & 0.062853 & 0.062136 & 0.071693 & 0.069248 & 0.068235 \\
\texttt{Geo}     & 0.059234 & {\bf 0.051997} & \textbf{0.050346} & 0.059624 & {\bf 0.053099} & \textbf{0.051445} \\
\texttt{CD}      & {\bf 0.057427} & 0.057290 & 0.057246 & {\bf 0.057962} & 0.057656 &  0.057569 \\
\bottomrule
\end{tabular}
\caption{Image reconstruction RMSE after $30$, $60$, and $90$ seconds of optimization.}\label{tab:CBCL-results}
\vspace{-10mm}
\end{table}

As shown in \Cref{tab:CBCL-results}, CD attains the lowest RMSE after $30$ seconds but improves only marginally afterwards, whereas the PSGA variants continue to decrease the error. After $60$ seconds, \texttt{Pol}, \texttt{Log}, and \texttt{Geo} outperform CD under both initializations, and after $90$ seconds \texttt{Geo} attains the lowest RMSE, while \texttt{Log-Lin} remains less accurate than CD. These results indicate promising finite-budget performance on this instance, although they do not establish a uniform advantage over CD, whose behavior may depend on initialization and implementation.

\vspace{-2mm}
\section{Conclusion}\label{sec:discussion}
We introduced a robust deep low-rank optimization model with a general class of nonsmooth fidelity losses and a nonsquared inter-layer balancing regularizer, and studied it from three angles: relative weak convexity, the geometry of its global minimizers together with a sharpness error bound, and the local convergence of projected subgradient methods under a unified diminishing step-size rule.
For depth $N\ge3$, the objective admits no single classical weak convexity modulus on the whole parameter space, whereas relative weak convexity with respect to an explicit polynomial kernel holds globally with a modulus depending only on $(a,\lambda,N)$. As discussed in \Cref{rem:rwc-vs-wc}, this makes all constants in our convergence results explicit except the sharpness modulus, which is itself explicit for two factors. The characterization of the balanced minimizer manifold and the injectivity of the residual Jacobian on its normal spaces explain the emergence of sharpness in deep factorizations, also under nonnegativity constraints, while \Cref{exa:unequal-widths,ex:equal_overparameterization} show that the bound may fail for unequal or overparameterized hidden-layer widths. Finally, the unified diminishing framework treats polynomial, logarithmic, logarithmic-linear, exponential, and geometric step sizes in a single last-iterate analysis that does not require the optimal value, and it highlights the trade-off between the fast rate of geometric steps and the robustness of nonsummable schedules to misspecified parameters.

\vspace{-1mm}
\appendix
\appendixnotitle\label{sec:app}
We provide here the proofs of \Cref{pro:gmm,prop:RGMM,prop:inj-Jac}.\\[2mm]
\textbf{Proof of \Cref{pro:gmm}.}
Let us consider $W^*\in \W^*$ as in \cref{eq:opt-sol}. We first show $\M(W^*)=\W^*$. The inclusion $\M(W^*)\subseteq\W^*$ follows directly from orthogonality. For the converse, let $W\in\mathcal W^*$, so that $\Phi(W)=0$, i.e., 
    $W_{N:1}=\widetilde X$ and $W_{k+1}^TW_{k+1}=W_kW_k^T,$ for any $k\in[N-1].$
    Repeatedly applying these balancing identities yields
    \begin{center}
    \vspace{1mm}
    $\wt X^T\wt X=W_{N:1}^TW_{N:1}
    =W_1^TW_2^T\cdots W_N^TW_N\cdots W_2W_1 =(W_1^TW_1)^N.$
    \vspace{1mm}
    \end{center}
    Since $\wt X=U\Sigma V^T$,
    $ (W_1^TW_1)^N=V\Sigma^2V^T.$
    We similarly have $(W_1^{*T}W_1^*)^N=V\Sigma^2V^T.$
    Both $W_1^TW_1$ and $W_1^{*T}W_1^*$ are positive semidefinite, thus, by uniqueness of the positive semidefinite $N$-th root,
    $W_1^TW_1=W_1^{*T}W_1^*.$
    Hence, there exists $Q_1\in\mathcal O(d_1)$ such that $W_1=Q_1W_1^*Q_0^T$ where $Q_0=I_n$.
    We proceed by induction. Suppose that, for some $k\ge 2$,
    $W_{k-1}=Q_{k-1}W_{k-1}^*Q_{k-2}^T$
    for an orthogonal matrix $Q_{k-1}\in\mathcal O(d_{k-1})$. Using the balancing identities,\vspace{-2.5mm}
    \begin{equation*}
    \begin{split}
        W_k^TW_k=W_{k-1}W_{k-1}^T &=
        Q_{k-1}W_{k-1}^*
        Q_{k-2}^TQ_{k-2}
        W_{k-1}^{*T}Q_{k-1}^T=
        Q_{k-1}W_{k-1}^*W_{k-1}^{*T}Q_{k-1}^T\\
        &=
        Q_{k-1}W_k^{*T}W_k^*Q_{k-1}^T=
        (W_k^*Q_{k-1}^T)^T(W_k^*Q_{k-1}^T).\\[-2.5mm]
    \end{split}
    \end{equation*}
    Therefore, by the same orthogonal-equivalence property, there exists $Q_k\in\mathcal O(d_k)$ such that $W_k=Q_kW_k^*Q_{k-1}^T.$
    Thus, by induction, there exist orthogonal matrices $Q_k\in\mathcal O(d_k),~ k\in[N-1],$
    and $\widetilde Q_N\in\mathcal O(m)$ such that
    $W_k=Q_kW_k^*Q_{k-1}^T,~ k\in[N-1],$
    and
    $W_N=\wt Q_NW_N^*Q_{N-1}^T.$
    It remains to show that $\wt Q_N$ can be chosen as $I_m$. From the product identity and $\wt X=U\Sigma V^T$, we obtain
    \begin{center}
    \vspace{1mm}
    $U\Sigma V^T=\wt X = W_{N:1} =
    \wt Q_NW_N^*\cdots W_1^* = \wt Q_N\widetilde X=\wt Q_NU\Sigma V^T.$
    \vspace{1mm}
    \end{center}
    Then, $V^TV=I_r$ together with the invertibility of $\Sigma$
    implies $\wt Q_NU=U$, i.e., 
    \begin{center}
    \vspace{1mm}
    $\wt Q_NW_N^*= \wt Q_NU\Sigma^{1/N}Q_{d_{N-1},r}^T = U\Sigma^{1/N}Q_{d_{N-1},r}^T = W_N^*,$
    \vspace{1mm}
    \end{center}
    and $W_N=W_N^*Q_{N-1}^T.$
    Thus, we may set $Q_N=I_m$. Hence,
    $W\!=\!(Q_kW_k^*Q_{k-1}^T)_{k=1}^N\in\M(W^*).$
    This verifies
    $\W^*\subseteq\M(W^*)$.
    Therefore, $\W^*=\M(W^*).$
    Now assume that $Z^*=(Z^*_k)_{k=1}^N\in W^*$. There exists $\ov Q_k \in \mO(d_k)$ for $k\in[N-1],$ such that $Z^*_k=\ov Q_kW^*_k\ov Q_{k-1}^T$ with $\ov Q_0=I_n$ and $\ov Q_N=I_m$. The orthogonality of $\ov Q_k$, $k\in [N]$, yields that $\rank(Z_k^*)=\rank(W^*_k)=r$ and $W^*_k=\ov Q_k^TZ^*_k\ov Q_{k-1}$. Thus, $\M(W^*)\subseteq \M(Z^*)$. Furthermore, $\M(W^*)\subseteq\W^*$ is direct from orthogonality, i.e., $\W^*=\M(Z^*)$.
    We next show that $\W^*$ is compact and compute its dimension.
    The set $\M(W^*)$ is the image of the compact $\G:=\prod_{k=1}^{N-1}\mO(d_k)$ under a smooth orbit mapping $\Psi_{W^*}\!:\!\G\to\M(W^*)$ defined~by
    $\Psi_{W^*}(Q):=Q\cdot W^*:=(Q_k W_k^*Q_{k-1}^T)_{k=1}^N$ where $Q=(Q_k)_{k=1}^{N-1}\in \G$, $Q_0=I_n$ and $Q_N=I_m$.
    Hence, the set $\W^*$ is compact.
    We define the stabilizer of $\W^*$ by
    \begin{center}
    \vspace{1mm}
    ${\rm Stab}(W^*):=\{Q\in\G: Q\cdot W^*=W^*\}.$
    \vspace{1mm}
    \end{center}
    By the structure of $W^*$ in \cref{eq:opt-sol}, $Q\in {\rm Stab}(W^*)$ implies that $Q_kQ_{d_k,r}=Q_{d_k,r}$ for all $k\in[N-1]$. From this together with $Q_k^TQ_k=I_{d_k}, ~k\in[N-1]$, it follows that\vspace{-2mm}
    \begin{equation}\label{eq:cha-stab}
        Q_k=
    \begin{bmatrix}
        I_r&0\\
        0&\wt Q_k
    \end{bmatrix}, \quad \text{with}\quad\wt Q_k\in\mathcal O(d_k-r), \quad \forall k\in [N-1].\\[-2mm]
    \end{equation}
    Conversely, if $Q=(Q_k)_{k=1}^{N-1}\in \G$ with $Q_k$ of form \cref{eq:cha-stab}, then $Q_kQ_{d_k,r}=Q_{d_k,r}$ for all $k\in[N-1]$; therefore $Q$ leaves every factor $W_k^*$ unchanged.
    Thus, ${\rm Stab}(W^*)$ is exactly the set of $Q=(Q_k)_{k=1}^{N-1}\in \G$ with $Q_k$ satisfying \cref{eq:cha-stab} and
    $\dim\big({\rm Stab}(W^*)\big)=\nicefrac{1}{2}\sum_{k=1}^{N-1} (d_k-r)(d_k-r-1)$. It follows from $\dim(\G)=\nicefrac{1}{2}\sum_{k=1}^{N-1} d_k(d_k-1)$ that
    \begin{center}
    \vspace{1mm}
    $\dim(\W^*)=\dim(\M(W^*)) =\dim(\G)-\dim\big({\rm Stab}(W^*)\big)= \tfrac{1}{2}\sum_{k=1}^{N-1} r(2d_k-r-1),$
    \vspace{1mm}
    \end{center}
    justifying the result.\hfill$\square$
$~$\\[3mm]
\textbf{Proof of \Cref{prop:RGMM}.}
For convenience, given $V^*\in \W^*$, define
\begingroup
\small
\begin{center}
\vspace{1mm}
$\mathfrak{S}(V^*)\!:=\!\left\{ (S_kV_k^*-V_k^*S_{k-1})_{k=1}^N\in\!\W \,:\, S_0=0_n, S_N=0_m,  S_k\in{\rm Skew}(d_k),\, k\in [N-1]  \right\}.$
\vspace{1mm}
\end{center}
\endgroup
\noindent We first show that $\mathfrak{S}(W^*)= T_{W^*}\W^*$, for $W^*\in \W^*$ as in \cref{eq:opt-sol}.
Let $(S_k)_{k=1}^{N-1}\in \wt\G:=\prod_{k=1}^{N-1}{\rm Skew}(d_k)$ and set $S_0=0_{n}$ and $S_N=0_{m}$.
For $k\in[N-1]$, define
$Q_k(t):=\exp(tS_k)$, together with
$Q_0(t)=I_n$ and $Q_N(t)=I_m$. Then
$Q_k(0)=I_{d_k}$ and $Q_k'(0)=S_k$ for $k\in[N-1]$, while
$Q_0'(0)=S_0$ and $Q_N'(0)=S_N$. Since $S_k^T=-S_k$,
\begin{center}
\vspace{1mm}
$Q_k(t)^TQ_k(t)=\exp(-tS_k)\exp(tS_k)=I_{d_k},
\quad k\in[N-1].$
\vspace{1mm}
\end{center}
Hence, $Q_k(t)\in\mO(d_k)$. Define
$W^*(t)=(W_k^*(t))_{k=1}^N$ by
$W_k^*(t):=Q_k(t)W_k^*Q_{k-1}(t)^T,$ $k\in[N].$
By \cref{pro:gmm}, $W^*(t)\in\W^*$, while $W^*(0)=W^*$. Moreover,
\begin{center}
\vspace{1mm}
$\tfrac{d}{dt}W^*_k(t)\big|_{t=0}=\big(Q_k'(t) W_k^* Q_{k-1}(t) + Q_k(t) W_k^* Q'_{k-1}(t)^T\big)\big|_{t=0}=S_k W_k^*-W_k^*S_{k-1},$
\vspace{1mm}
\end{center}
for all $k\in[N]$. 
Thus, $\mathfrak S(W^*)\subseteq\T_{W^*}\W^*$.
We next prove the reverse inclusion. By the orbit representation in \cref{pro:gmm}, $\W^*$ is a smooth manifold with $\dim(\T_{W^*}\W^*)
=\dim(\W^*)=
\nicefrac12\sum_{k=1}^{N-1}r(2d_k-r-1).$
To determine the dimension of $\mathfrak S(W^*)$, consider the linear mapping
$\mathcal L:\wt\G\to\W$ defined by
\begin{center}
\vspace{1mm}
$\mathcal L(S_1,\ldots,S_{N-1})
:=
(S_kW_k^*-W_k^*S_{k-1})_{k=1}^N,$
\vspace{1mm}
\end{center}
where $S_0=0_n$ and $S_N=0_m$. By definition,
${\rm Im}\, \mL=\mathfrak S(W^*)$.
Let $S=(S_k)_{k=1}^{N-1}\in\ker\mL$. Then,\vspace{-2mm}
\begin{equation}\label{eq:System}
S_kW_k^*=W_k^*S_{k-1}, \quad \forall k\in[N].\\[-2mm]
\end{equation}
Since $S_0 = 0$, the first equation simplifies to
$ S_1 W_1^* = 0.$ Using the structure of $W^*$ in \cref{eq:opt-sol} and $S_1^T=-S_1$, we have $S_1Q_{d_1,r}=0_{d_1\times r}$ and $Q_{d_{1},r}^TS_1=0$. These imply that $
S_1=
\begin{bmatrix}
0&0\\
0&\wt S_1
\end{bmatrix},$ for some $\wt S_1\in{\rm Skew}(d_1-r).$ Furthermore, it follows from \cref{eq:System} and \cref{eq:opt-sol} that $S_2W^*_2=W^*_2S_1=Q_{d_2,r}\Sigma^{\nicefrac{1}{N}}Q_{d_{1},r}^TS_1=0$.
Proceeding inductively, we obtain
\begin{center}
\vspace{1mm}
$S_k=
\begin{bmatrix}
0&0\\
0&\wt S_k
\end{bmatrix}
\quad \text{for some} \quad
\wt S_k\in{\rm Skew}(d_k-r), \quad\forall k\in [N-1].$
\vspace{1mm}
\end{center}
Consequently,
$\dim(\ker\mL)
=\nicefrac12\sum_{k=1}^{N-1}(d_k-r)(d_k-r-1).$
On the other hand, $\dim(\wt\G)=\nicefrac{1}{2}\sum_{k=1}^{N-1}d_k(d_k-1)$, i.e.,
\begin{center}
\vspace{1mm}
$\dim\big(\mathfrak S(W^*)\big)=
\dim(\wt\G)-\dim(\ker\mathcal L)=
\tfrac12\sum_{k=1}^{N-1}r(2d_k-r-1).$
\vspace{1mm}
\end{center}
Therefore, $\dim\big(\mathfrak S(W^*)\big)=\dim(\T_{W^*}\W^*)$. Since
$\mathfrak S(W^*)\subseteq\T_{W^*}\W^*$, we conclude that
\begin{center}
\vspace{1mm}
$\mathfrak S(W^*)=\T_{W^*}\W^*.$
\vspace{1mm}
\end{center}
Now assume that $Z^*\in\W^*$. By \Cref{pro:gmm} there exist $Q_k\in\mathcal O(d_k)$, $k\in[N-1]$, with $Q_0=I_n$ and $Q_N=I_m$, such that
$Z_k^*=Q_kW_k^*Q_{k-1}^T,$ $k\in[N].$
Define the linear isometry $\func{\msQ}{\W}{\W}$ by
$\msQ(W):= (Q_kW_kQ_{k-1}^T)_{k=1}^N.$
Since
$\W^*=\M(W^*)$, we have
$\msQ(\W^*)=\W^*$ and
$\msQ(W^*)=Z^*.$ Consequently,\vspace{-2.5mm}
\begin{equation}\label{eq:tan1}
    \T_{Z^*}\W^*
=\msQ\big(\T_{W^*}\W^*\big).\\[-2mm]
\end{equation}
Applying the tangent-space characterization at $W^*$,
$\T_{W^*}\W^*=\mathfrak{S}(W^*)$,
we obtain
\begin{center}
    \vspace{1mm}
$Q_k(S_kW_k^*-W_k^*S_{k-1})Q_{k-1}^T
=(Q_kS_kQ_k^T)Z_k^*-Z_k^*(Q_{k-1}S_{k-1}Q_{k-1}^T).$
    \vspace{1mm}
\end{center}
Set $\wh S_k:=Q_kS_kQ_k^T,$ $k\in[N-1],$ $\wh S_0:=0_n$, and $\wh S_N:=0_m$. Since orthogonal conjugation preserves skew-symmetry,
$\wh S_k\in{\rm Skew}(d_k)$.
Moreover, the map
$S_k\mapsto Q_kS_kQ_k^T$
is a bijection of ${\rm Skew}(d_k)$ onto itself, with inverse
$\wh S_k\mapsto Q_k^T\wh S_kQ_k.$
Hence,
$\msQ\big(\mathcal T_{W^*}\mathcal W^*\big)
=\mathfrak{S}(Z^*).$
Therefore, the characterization follows by \cref{eq:tan1},
completing the proof.\hfill$\square$
$~$\\[3mm]
\textbf{Proof of \Cref{prop:inj-Jac}.}
Let $Z^* \in \W^*$ and $\Delta\in \mN_{Z^*}\W^*$. Fix  $i\in [N-1]$ and $S_i\in\mathrm{Skew(r)}$, and set $S_0=0_n$, $S_{N}=0_m$, and $S_k=0_r$, for all $k\in[N-1]\setminus\{i\}$. In light of \Cref{prop:RGMM}, $Z:=(S_k Z_k^*-Z_k^*S_{k-1})_{k=1}^N\in \T_{Z^*}\W^*$ for any $S_i\in{\rm Skew}(r)$. The orthogonality condition $\langle \Delta, Z \rangle = 0$ implies that
\begin{center}
\vspace{1mm}
$\langle \Delta_N, -Z_N^* S_{N-1} \rangle + \langle \Delta_{N-1}, S_{N-1} Z_{N-1}^* - Z_{N-1}^* S_{N-2} \rangle + \dots + \langle \Delta_1, S_1 Z_1^* \rangle = 0,$
\vspace{1mm}
\end{center}
i.e.,
$\innprod{\Delta_i Z_i^{*T} - Z_{i+1}^{*T} \Delta_{i+1}}{S_i}=0$ for all $S_i \in {\rm Skew}(r).$
Thus, the matrix $\Delta_i Z_i^{*T} - Z_{i+1}^{*T} \Delta_{i+1}$ is symmetric.
Since $i$ is arbitrary, the matrix $H_k:=\Delta_k Z_k^{*T} - Z_{k+1}^{*T} \Delta_{k+1}$ is symmetric for all $k\in[N-1]$.\\
Now, let $\Delta$ lie in the kernel of the Jacobian operator, i.e., $\mathcal{J}_{Z^*}[\Delta] = \nabla \Phi(Z^*)[\Delta] = 0$. The differential of the balance constraints gives
\begin{center}
\vspace{1mm}
$\mathcal{J}_{\text{bal}, k} = Z_{k+1}^{*T} \Delta_{k+1} + \Delta_{k+1}^T Z_{k+1}^* - \Delta_k Z_k^{*T} - Z_k^* \Delta_k^T = -H_k - H_k^T = -2H_k = 0.$
\vspace{1mm}
\end{center}
Thus, $H_k = 0$, i.e.,\vspace{-3mm}
\begin{equation}\label{eq:correct_recurrence}
\Delta_k Z_k^{*T} = Z_{k+1}^{*T} \Delta_{k+1}, \quad \forall k \in [N-1].\\[-2mm]
\end{equation}
By \Cref{pro:gmm}, $Z^*\in\M(W^*)$ in which $W^*\in\W^*$ is given
by \Cref{eq:opt-sol}. Consequently, there exist $Q_k\in\mO(r)$,
$k\in[N-1]$, such that, with $U_0=V$, $U_k=Q_kQ_{d_k,r}~(k\in[N-1])$, $U_N=U$ and $D=\Sigma^{\nicefrac{1}{N}}$,\vspace{-2.5mm}
\begin{equation}\label{eq:SVD}
    Z_k^*=U_kDU_{k-1}^T, \quad \forall k\in[N].\\[-3mm]
\end{equation}
Here, $D=\operatorname{diag}(\wt\sigma_1,\dots,\wt\sigma_r)$,
where $\wt\sigma_i=\sigma_i^{\nicefrac{1}{N}}>0$ is the
$N$-th root of the $i$-th singular value.
Let us define the reduced variation matrices $\widetilde{\Delta}_k := U_k^T \Delta_k U_{k-1} \in \mathbb{R}^{r \times r}$. Substituting the SVD representations into \cref{eq:correct_recurrence}, we deduce
\begin{center}
\vspace{1mm}
$\Delta_k (U_{k-1} D U_k^T) = (U_k D U_{k+1}^T) \Delta_{k+1}.$
\vspace{1mm}
\end{center}
Premultiplying by $U_k^T$ and postmultiplying by $U_k$ yields
$\widetilde{\Delta}_k D = D \widetilde{\Delta}_{k+1},$ for all $k \in [N-1].$
Then, for any indices $(i,j)$, we obtain\vspace{-2.5mm}
\begin{equation}\label{eq:elem_recurrence}
(\widetilde{\Delta}_{k+1})_{ij}\! = \!\tfrac{\wt\sigma_j}{\wt\sigma_i} (\widetilde{\Delta}_k)_{ij} = \big(\tfrac{\wt\sigma_j}{\wt\sigma_i}\big)^2 (\widetilde{\Delta}_k)_{ij}=\ldots=\big(\tfrac{\wt\sigma_j}{\wt\sigma_i}\big)^k (\widetilde{\Delta}_1)_{ij}, \quad \forall k \in [N-1].\\[-2mm]
\end{equation}
The differential of the product term gives\vspace{-2.5mm}
\begin{equation}\label{eq:prod_jac}
\mathcal{J}_{\text{prod}} = \textstyle\sum_{k=1}^N Z_{N}^*Z_{N-1}^*\ldots Z_{k+1}^* \Delta_k Z_{k-1}^*Z_{k-2}^*\ldots Z_1^* = 0.\\[-2mm]
\end{equation}
Using the SVD representation \cref{eq:SVD}, the sub-product terms simplify to
\begin{center}
\vspace{1mm}
$Z_{N}^*Z_{N-1}^*\ldots Z_{k+1}^* = U_N D^{N-k} U_k^T \quad \text{and} \quad Z_{k-1}^*Z_{k-2}^*\ldots Z_1^* = U_{k-1} D^{k-1} U_0^T.$
\vspace{1mm}
\end{center}
Substituting these sub-products back into \cref{eq:prod_jac} yields
\begin{center}
\vspace{1mm}
$\sum_{k=1}^N U_N D^{N-k} \left( U_k^T \Delta_k U_{k-1} \right) D^{k-1} U_0^T = \sum_{k=1}^N D^{N-k} \wt{\Delta}_k D^{k-1}= 0,$
\vspace{1mm}
\end{center}
where we pre-multiply by $U_N^T$ and post-multiply by $U_0$. Taking the $(i,j)$-th entry and using \cref{eq:elem_recurrence}, we obtain
\begin{center}
\vspace{1mm}
$\sum_{k=1}^N \wt\sigma_i^{N-k} \left[ \left(\tfrac{\wt\sigma_j}{\wt\sigma_i}\right)^{k-1} (\wt{\Delta}_1)_{ij} \right] \wt\sigma_j^{k-1} =(\wt{\Delta}_1)_{ij} \sum_{k=1}^N \wt\sigma_i^{N-2k+1} \wt\sigma_j^{2k-2}= 0.$
\vspace{1mm}
\end{center}
Since $\wt\sigma_i,\wt\sigma_j>0$, we obtain $\wt{\Delta}_1=0$.
It follows from \cref{eq:elem_recurrence} that
$\wt{\Delta}_k=0$ for all $k\in[N]$.
Consequently, if $N\ge3$, then $\Delta_k=0$ for all
$k=2,\dots,N-1$, since
$\wt{\Delta}_k=U_k^T\Delta_kU_{k-1}=0$
and $U_k,U_{k-1}\in\mO(r)$.
It remains to show that $\Delta_1=0$ and $\Delta_N=0$.
Since $\wt\Delta_1=U_1^T\Delta_1V=0$ with $U_1\in\mO(r)$, we have $\Delta_1V=0$, and similarly $\wt\Delta_N=U^T\Delta_NU_{N-1}=0$ with $U_{N-1}\in\mO(r)$ gives $U^T\Delta_N=0$. Using \cref{eq:SVD}, we obtain, for every $N\ge2$,
\begin{center}
\vspace{1mm}
$\Delta_1 Z_1^{*T}=\Delta_1VDU_1^T=0
    \quad\text{and}\quad
    Z_N^{*T}\Delta_N=U_{N-1}DU^T\Delta_N=0.$
\vspace{1mm}
\end{center}
Moreover, \cref{eq:prod_jac} reduces to
\begin{center}
\vspace{1mm}
$\J_{\text{prod}} = Z_{N}^*Z_{N-1}^*\ldots Z_{2}^* \Delta_1 + \Delta_N Z_{N-1}^*\ldots Z_{1}^* = 0.$
\vspace{1mm}
\end{center}
Premultiplying by $Z_2^{*T} \dots Z_N^{*T}$ and using $Z_N^{*T} \Delta_N = 0$, we obtain
\begin{center}
\vspace{1mm}
$Z_2^{*T} \dots Z_N^{*T} Z_{N}^*Z_{N-1}^*\ldots Z_{2}^* \Delta_1 = 0.$
\vspace{1mm}
\end{center}
Furthermore, we have
$Z_{N}^*Z_{N-1}^*\ldots Z_{2}^*=U_ND^{N-1}U_1^T$,
and it has full column rank \(r\) since all diagonal entries of \(D\) are positive and as a result
\(D^{N-1}\) is nonsingular.
Consequently,
\(Z_2^{*T} \dots Z_N^{*T} Z_{N}^*Z_{N-1}^*\ldots Z_{2}^*=U_1D^{2N-2}U_1^T\) is positive definite,
which implies \(\Delta_1=0\).
Substituting $\Delta_1 = 0$ back into the simplified expression $\J_{\text{prod}}$ leaves $\Delta_N Z_{N-1}^*\ldots Z_{1}^* = 0$. Since $Z_{N-1}^*\ldots Z_{1}^* \in \mathbb{R}^{r \times n}$ is full row rank, postmultiplying by its right pseudo-inverse
yields
$\Delta_N = 0.$
Hence, $\Delta = 0$, and $\mathcal{J}_{Z^*}$ is injective on $\mathcal{N}_{Z^*}\mathcal{W}^*$, giving our desired result.\hfill$\square$


\vspace{2mm}
\bibliographystyle{siamplain}
\bibliography{references}
\end{document}

%% file: ex_shared.tex
\usepackage{lipsum}
\usepackage{amsfonts}
\usepackage{graphicx}
\usepackage{epstopdf}
\usepackage{algorithmic}
\ifpdf
  \DeclareGraphicsExtensions{.eps,.pdf,.png,.jpg}
\else
  \DeclareGraphicsExtensions{.eps}
\fi

\newsiamremark{remark}{Remark}
\newsiamremark{hypothesis}{Hypothesis}
\crefname{hypothesis}{Hypothesis}{Hypotheses}
\newsiamthm{claim}{Claim}
\newsiamremark{fact}{Fact}
\crefname{fact}{Fact}{Facts}

\headers{Robust Deep Low-Rank Optimization}{M. Rahimi and M. Ahookhosh}

\title{
Robust Deep Low-Rank Optimization: Relative Weak Convexity, sharpness, subgradient methods
\thanks{...
\funding{We acknowledge the support by the \emph{Research Foundation Flanders (FWO)} research project G081222N and
	\emph{UA BOF DocPRO4 projects} with ID 46929 and 48996.}}}

\author{Morteza Rahimi\thanks{Department of Mathematics, University of Antwerp, Middelheimlaan 1, B-2020 Antwerp, Belgium
  (\email{morteza.rahimi@uantwerpen.be}).}
\and Masoud Ahookhosh\thanks{Department of Electrical Engineering (ESAT-STADIUS), KU Leuven, Kasteelpark Arenberg 10, B-3001 Leuven, Belgium
  (\email{masoud.ahookhosh@kuleuven.be}).}}

\usepackage{amsopn}
\DeclareMathOperator{\diag}{diag}
